\documentclass[10pt, reqno]{amsart}
\usepackage{lmodern,amsmath,amssymb,amsthm,mathtools,microtype,booktabs, amsfonts}
\usepackage{url, hyperref, cite}
\usepackage{xcolor}

\usepackage{enumitem}
\setlist[enumerate]{wide=0pt, leftmargin=*, label=(\alph*), itemsep=5pt+1pt-2pt}
\setlist[itemize]{wide=0pt, leftmargin=*, itemsep=5pt+1pt-2pt}

\usepackage{mathabx}
\newtheorem{theorem}{Theorem}[section]
\newtheorem{lemma}[theorem]{Lemma}

\newtheorem{proposition}[theorem]{Proposition}
\theoremstyle{remark}
\newtheorem{remark}[theorem]{Remark}
\newcommand{\A}{\mathcal{A}}
\newcommand{\B}{\mathcal{B}}
\renewcommand{\P}{\mathcal{P}}
\newcommand{\PP}{\mathbb{P}}
\newcommand{\1}{\mathbf{1}}
\newcommand{\ph}{\varphi}

\newcommand{\EE}{\mathbb{E}}
\newcommand{\Q}{\mathbb{Q}}
\newcommand{\R}{\mathbb{R}}

\renewcommand{\S}{\mathcal{S}}
\newcommand{\Z}{\mathbb{Z}}
\renewcommand{\L}{\mathcal{L}}
\renewcommand{\pmod}[1]{~(\operatorname{mod} #1)}

\renewcommand{\Im}{\operatorname{Im}}

\title[Primitive root biases for prime pairs II]{Primitive Root Biases for Prime Pairs II:\\Density Formulas, Extreme Biases, and Singular Limiting Distributions}
\author{Stephan Ramon Garcia}
\address{Department of Mathematics and Statistics, Pomona College, 610 N. College Ave., Claremont, CA 91711, USA}
\email{stephan.garcia@pomona.edu}
\urladdr{\url{https://stephangarcia.sites.pomona.edu/}}

\thanks{Partially supported by NSF grant DMS-2452084.}
\subjclass[2020]{11N05, 11N36, 11N60, 11K65, 11J82, 28A78}
\keywords{Prime pairs, primitive roots, Euler's totient function, Bateman--Horn conjecture, limiting distribution, Selberg sieve, Liouville numbers, singular measures}
\hypersetup{pdftitle={Primitive Root Biases for Prime Pairs II: Density Formulas, Extreme Biases, and Singular Limiting Distributions}, pdfauthor={Stephan Ramon Garcia}, pdfkeywords={Prime pairs, primitive roots, Euler's totient function, Liouville numbers}}
\begin{document}

\begin{abstract}
Assuming the Bateman--Horn conjecture, we establish the existence of the relative density $\delta_k$ of prime pairs $p,p+k$ such that $\ph(p-1) < \ph(p+k-1)$, for each fixed positive even integer $k$. We prove that $0 < \delta_k < 1$, although these densities can be arbitrarily close to both $0$ and $1$ as $k$ varies. Along suitable sequences of gaps, the exceptional densities tend to zero faster than any fixed negative power of the gap. We obtain an explicit integral formula for $\delta_k$ and establish a previously conjectured formula in the twin-prime case. Using a series of independent random variables, we construct a limiting distribution for the logarithmic totient quotient $\log ( \ph(p-1) / \ph(p+k-1) )$ whose distribution function is continuous, strictly increasing, and singular. We obtain an infinite-product representation of its Fourier--Stieltjes transform and prove that the limiting measure and all of its positive integer convolution powers are concentrated on the logarithms of positive Liouville numbers. The probabilistic construction and singularity results are independent of the Bateman--Horn conjecture.
\end{abstract}

\dedicatory{Dedicated to Florian Luca}
\maketitle

\section{Introduction}

\phantomsection\label{Not:Totient}
For a prime $p$, the multiplicative group $(\Z/p\Z)^\times$ is cyclic of order $p-1$ and consequently has exactly $\ph(p-1)$ generators (primitive roots), in which $\ph$ denotes Euler's totient function. How often does the larger member of a prime pair have more primitive roots than the smaller one?  The question is particularly striking for twin primes. The author, Kahoro, and Luca found numerical evidence that $\ph(p-1) < \ph(p+1)$ for only about $2\%$ of twin-prime pairs \cite{GarciaKahoroLuca}. Assuming the Bateman--Horn conjecture, they established a positive lower density relative to the twin primes for each of the two strict inequalities \cite[Thms.~1 and 4]{GarciaKahoroLuca} and conjectured an explicit formula for the density of the exceptional pairs \cite[Conj.~2]{GarciaKahoroLuca}. The author, Luca, and Schaaff \cite{PRBPP1} subsequently extended the positive lower relative density results to prime pairs with any fixed positive even gap, also under Bateman--Horn. Their computations also revealed extreme variations in the direction and strength of the bias as the gap varies.

In this long-delayed sequel to \cite{PRBPP1}, assuming Bateman--Horn, we prove that the relative densities exist, obtain an explicit integral formula for their evaluation, and resolve the twin-prime density conjecture. We also quantify how pronounced the biases can become along suitable sequences of gaps. A second theme of the paper is the construction and study of a limiting distribution for the logarithmic totient quotient $\log ( \ph(p-1) / \ph(p+k-1)  )$. We establish that its distribution function is continuous, strictly increasing, and singular, and we obtain an infinite-product representation of its Fourier--Stieltjes transform. Moreover, we show that the limiting measure is concentrated on the set of logarithms of positive Liouville numbers, which has Hausdorff dimension zero.

We require a small amount of notation to state our main results.
For a positive even integer $k$, let
\phantomsection\label{Not:PrimePairs}
\begin{equation*}
    \P_k(x) = \{p \leq x:\text{$p$ and $p+k$ are prime}\}    
    \qquad \text{and} \qquad \pi_k(x) = \#\P_k(x),
\end{equation*}
in which $\#$ denotes cardinality. Throughout this paper, $p$, $q$, and $\ell$ denote primes, and the gap $k$ is fixed in limits as $x \to \infty$, unless otherwise indicated. We assume familiarity with the Bateman--Horn conjecture \cite{BatemanHorn}, a key ingredient of our first paper \cite{PRBPP1} (in fact, it was Florian Luca who first introduced us to the conjecture). For a brief introduction to the conjecture, see \cite{WIBHC}; an in-depth exposition is \cite{BHCHHA}.

Our first main result concerns the relative densities.

\begin{theorem}\label{Theorem:Main}
Assume the Bateman--Horn conjecture for fixed pairs of admissible linear polynomials.
\begin{enumerate}
    \item For every positive even integer $k$, the relative density
\begin{equation}\label{eq:delta}
    \delta_k = \lim_{x \to \infty}
    \frac{\#\{p \in \P_k(x):\ph(p-1) < \ph(p+k-1)\}}{\pi_k(x)}
\end{equation}
exists and satisfies $0 < \delta_k < 1$.

    \item For every positive even integer $k$,
\begin{equation}\label{eq:inversion}
    \delta_k = \frac{1}{2}-\frac{1}{\pi} \lim_{T \to \infty}
    \int_0^T\frac{\Im\Phi_k(t)}{t}\,dt,
\end{equation}
in which
\begin{align}\label{eq:Fourier}
    \Phi_k(t)
    &= \prod_{q \mid (k+1)}\left(1+\frac{(q/(q-1))^{it}-1}{q-2}\right)
    \prod_{q \mid (k-1)}\left(1+\frac{(q/(q-1))^{-it}-1}{q-2}\right)\nonumber\\
    &\quad\times\prod_{q \nmid k(k^2-1)}
    \left(1-\frac{2(1-\cos(t \log(q/(q-1))))}{q-2}\right).
\end{align}
    \item The twin-prime density is given by
\begin{equation}\label{eq:Twin}
    \delta_2 = \lim_{y \to \infty}
    \left(\prod_{5 \leq q \leq y}\frac{q-4}{q-2}\right)
    \sum_{\substack{u,v \geq 1,\, uv~\mathrm{squarefree}\\
        q \mid uv\, \Rightarrow \, 5 \leq q \leq y\\
        \ph(u)/(2u) < \ph(v)/(3v)}} \,\, \prod_{q \mid uv}\frac{1}{q-4}.
\end{equation}

    \item For each positive even integer $k$ not divisible by $3$, let $Q$ be the least prime not dividing $3k$. Then
    \begin{equation}\label{eq:ExponentialBias}
        \begin{cases}
            \delta_k \leq \exp(-Q\log Q\log(3/2) + O(Q))
            &\text{if $k \equiv 2 \pmod{6}$},\\[4pt]
            1 - \delta_k \leq \exp(-Q\log Q\log(3/2) + O(Q))
            &\text{if $k \equiv 4 \pmod{6}$},
        \end{cases}
    \end{equation}
    in which the implied constants are absolute. In particular,
    \begin{equation}\label{eq:InfSup}
        \inf_{\substack{k \geq 2\\k \equiv 2 \pmod{6}}}\delta_k = 0
        \qquad\text{and}\qquad
        \sup_{\substack{k \geq 2\\k \equiv 4 \pmod{6}}}\delta_k = 1.
    \end{equation}
    Neither the infimum nor the supremum is attained.
\end{enumerate}
\end{theorem}

Part (d) shows that the bias can be arbitrarily pronounced in either direction, although it is never total by (a). It quantifies the dependence on $k\bmod 6$ and on divisibility of $k$ by small primes, phenomena observed in numerical computations conducted by the author, Luca, and Schaaff \cite{PRBPP1}.
We also remark that (c) proves a conjecture proposed by the author, Kahoro, and Luca in 2019 \cite[Conj.~2, eq.~(5-1)]{GarciaKahoroLuca}.

Table~\ref{Table:Densities} compares numerical approximations of the densities $\delta_k$ with the observed proportions computed from the data in \cite[Table~1]{PRBPP1}. The agreement is good.

\begin{table}[!htbp]
    \centering
    \small
    \setlength{\tabcolsep}{4pt}
    \begin{tabular}{rrr@{\qquad}rrr}
        \toprule
        $k$ & $\delta_k$ & Observed & $k$ & $\delta_k$ & Observed \\
        \midrule
        $2$ & $0.02009$ & $0.02008$ & $62$ & $0.00135$ & $0.00135$ \\
        $4$ & $0.97989$ & $0.98003$ & $64$ & $0.99853$ & $0.99853$ \\
        $6$ & $0.59140$ & $0.59479$ & $66$ & $0.68095$ & $0.69371$ \\
        $8$ & $0.02045$ & $0.02029$ & $68$ & $0.01685$ & $0.01680$ \\
        $10$ & $1 - 5.85 \times 10^{-5}$ & $1 - 5.39 \times 10^{-5}$ & $70$ & $1 - 2.22 \times 10^{-10}$ & $1$ \\
        $12$ & $0.50460$ & $0.50785$ & $72$ & $0.50002$ & $0.50465$ \\
        $14$ & $1.78 \times 10^{-9}$ & $1.76 \times 10^{-6}$ & $74$ & $3.63 \times 10^{-5}$ & $4.39 \times 10^{-5}$ \\
        $16$ & $1 - 4.00 \times 10^{-5}$ & $1 - 4.51 \times 10^{-5}$ & $76$ & $1 - 2.28 \times 10^{-5}$ & $1 - 1.86 \times 10^{-5}$ \\
        $18$ & $0.50129$ & $0.50512$ & $78$ & $0.55513$ & $0.56366$ \\
        $20$ & $2.13 \times 10^{-9}$ & $2.12 \times 10^{-6}$ & $80$ & $5.87 \times 10^{-5}$ & $5.97 \times 10^{-5}$ \\
        $22$ & $0.99980$ & $0.99981$ & $82$ & $0.97999$ & $0.97995$ \\
        $24$ & $0.34989$ & $0.35761$ & $84$ & $0.31988$ & $0.33654$ \\
        $26$ & $0.01719$ & $0.01715$ & $86$ & $0.01977$ & $0.01980$ \\
        $28$ & $0.99817$ & $0.99821$ & $88$ & $0.98519$ & $0.98517$ \\
        $30$ & $0.50059$ & $0.51015$ & $90$ & $0.37360$ & $0.39344$ \\
        $32$ & $0.01443$ & $0.01449$ & $92$ & $0.01964$ & $0.01978$ \\
        $34$ & $0.98761$ & $0.98771$ & $94$ & $0.98020$ & $0.98026$ \\
        $36$ & $0.72753$ & $0.73893$ & $96$ & $0.66387$ & $0.67468$ \\
        $38$ & $0.01441$ & $0.01447$ & $98$ & $0.00022$ & $0.00022$ \\
        $40$ & $1 - 5.27 \times 10^{-6}$ & $1 - 4.23 \times 10^{-6}$ & $100$ & $1 - 1.15 \times 10^{-6}$ & $1 - 1.59 \times 10^{-6}$ \\
        $42$ & $0.50012$ & $0.50721$ & $102$ & $0.50001$ & $0.50574$ \\
        $44$ & $8.78 \times 10^{-7}$ & $3.81 \times 10^{-6}$ & $104$ & $2.40 \times 10^{-13}$ & $5.81 \times 10^{-6}$ \\
        $46$ & $1 - 2.96 \times 10^{-5}$ & $1 - 2.42 \times 10^{-5}$ & $106$ & $1 - 1.27 \times 10^{-9}$ & $1$ \\
        $48$ & $0.45858$ & $0.46431$ & $108$ & $0.50001$ & $0.50526$ \\
        $50$ & $2.35 \times 10^{-5}$ & $2.54 \times 10^{-5}$ & $110$ & $1.06 \times 10^{-6}$ & $7.61 \times 10^{-6}$ \\
        $52$ & $0.98546$ & $0.98552$ & $112$ & $0.99831$ & $0.99829$ \\
        $54$ & $0.31787$ & $0.32880$ & $114$ & $0.33799$ & $0.34990$ \\
        $56$ & $0.00135$ & $0.00134$ & $116$ & $0.01550$ & $0.01547$ \\
        $58$ & $0.98263$ & $0.98264$ & $118$ & $0.98348$ & $0.98353$ \\
        $60$ & $0.50009$ & $0.51260$ & $120$ & $0.57559$ & $0.59954$ \\
        \bottomrule
    \end{tabular}
    \caption{\footnotesize Numerical approximations of $\delta_k$ for positive even integers $k \leq 120$, compared with the observed proportions among the first $20$ million primes from \cite[Table~1]{PRBPP1}. The approximations were obtained by discretized convolution using the local weights in \eqref{eq:Local}, with prime cutoff $y = 100000$, rounding each $a_q$ to the nearest multiple of $10^{-6}$ and counting half the mass at the point $0$.}
    \label{Table:Densities}
\end{table}

The relative densities in Theorem~\ref{Theorem:Main} arise from a limiting distribution for the logarithmic totient quotient. The properties of this distribution are of independent interest and constitute the second main theme of this paper.

\begin{theorem}\label{Theorem:LimitingLaw}
For each positive even integer $k$, there is a continuous, strictly increasing distribution function $F_k$ on $\R$ with
the following properties.
\begin{enumerate}
    \item Assume the Bateman--Horn conjecture for fixed pairs of admissible linear polynomials. For every $u \in \R$,
    \begin{equation}\label{eq:Main}
        \lim_{x \to \infty}
        \frac{\#\big\{p \in \P_k(x):\log  ( \ph(p-1) / \ph(p+k-1) ) \leq u\big\}}{\pi_k(x)}
        = F_k(u).
    \end{equation}
    Moreover, the relative density of ties is zero and $\delta_k = F_k(0)$.

    \item The Fourier--Stieltjes transform of $F_k$ is the infinite product $\Phi_k$ in \eqref{eq:Fourier}, which
    converges locally uniformly on $\R$. For every $u \in \R$,
    \begin{equation}\label{eq:cdfinversion}
        F_k(u) = \frac{1}{2}-\frac{1}{\pi} \lim_{T \to \infty}\int_0^T
        \frac{\Im(e^{-itu}\Phi_k(t))}{t}\,dt.
    \end{equation}
\end{enumerate}
\end{theorem}

The limiting distribution in Theorem~\ref{Theorem:LimitingLaw} has a striking feature: although $F_k$ is continuous and
strictly increasing, its associated measure is concentrated on a set of Hausdorff dimension zero. Moreover, this
phenomenon persists under repeated convolution and has consequences for the decay of its Fourier--Stieltjes transform.

\begin{theorem}\label{Theorem:Singularity}
Let $k$ be a positive even integer and let $\mu_k$ be the Lebesgue--Stieltjes measure associated with the distribution
function $F_k$ in Theorem~\ref{Theorem:LimitingLaw}.
\begin{enumerate}
    \item For every positive integer $m$, the convolution power $\mu_k^{*m}$ is concentrated on the set of logarithms of
    positive Liouville numbers, which has Hausdorff dimension zero. In particular, $\mu_k$ and all of its positive
    integer convolution powers are singular continuous, and $F_k' = 0$ almost everywhere.

    \item The Fourier--Stieltjes transform $\Phi_k$ does not belong to $L^r(\R)$ for any $0 < r < \infty$.
\end{enumerate}
\end{theorem}

In particular, there is no $\alpha > 0$ such that $\Phi_k(t) = O(|t|^{-\alpha})$ as $|t| \to \infty$.

The study of limiting distributions of arithmetic functions has its roots in Schoenberg's theorem on $\ph(n)/n$ \cite{Schoenberg1928} and the work of Erd\H{o}s and Wintner \cite{ErdosWintner}; see also
\cite{Kowalski}. 
For additive functions on shifted primes, K\'{a}tai \cite{Katai} established sufficient conditions for the existence of a
limiting distribution, and Hildebrand \cite{Hildebrand} established an analogue of the Erd\H{o}s--Wintner theorem. See also
\cite{TenenbaumNote} for the relation between the limiting distributions over the integers and over shifted primes.

More closely related to our arithmetic problem, the author and Luca \cite{GarciaLuca} proved that for each fixed positive integer $d$, the inequalities $\ph(p-d) < \ph(p+d)$ and $\ph(p-d) > \ph(p+d)$ each have relative density $1/2$
among the primes. De Koninck and K\'{a}tai gave a probabilistic proof in the case $d = 1$ and they studied limiting distributions of differences of additive functions at $p+d$ and $p-d$ \cite{DeKoninckKataiShifted}. In contrast, in our setting both $p$ and $p+k$ must be prime. The resulting local distributions must account for the excluded residue classes $0$ and $-k$ at each prime, so the one-prime limiting laws do not directly give the prime-pair law. We construct the limiting distributions as laws of absolutely convergent series of independent random variables. The probabilistic construction is independent of Bateman--Horn; the conjecture enters when we identify these laws with the arithmetic distributions.

Under Dickson's conjecture, the author, Luca, Shi, and Udell \cite{GarciaLucaShiUdell} proved that 
$\{ \ph(p-1)/\ph(p+1) : \text{$p,p+2$ are prime}\}$ is dense in $(0,\infty)$.
Theorem~\ref{Theorem:LimitingLaw}(a) gives a statistical counterpart: under Bateman--Horn, every nonempty open subinterval of $(0,\infty)$ contains a positive limiting proportion of the quotients $\ph(p - 1)/\ph(p + 1)$ as $p,p + 2$ range over the twin primes.

The singularity of the limiting distribution of $\log(n/\ph(n))$ follows from a theorem of Erd\H{o}s on strongly additive functions \cite[Sec.~3]{ErdosSmoothness}; for singularity of the limiting distribution of $\ph(p-1)/(p-1)$ over the primes, see \cite[Sec.~1]{DeshouillersHassani}. Our treatment of prime-pair quotients uses a decomposition of prime-indexed random series akin to that of Peled, Peres, Pitman, and Tanaka \cite[Thm.~1.4, Sec.~5, and Rem.~5.1]{PeledPeresPitmanTanaka}. We use it to obtain rational approximations and establish the Liouville property for all positive integer convolution powers.

\subsection{Organization}\label{Subsection:Organization}
We establish the three main theorems as follows.
\begin{itemize}
    \item Section~\ref{Section:Finite} establishes the residue-class and sieve estimates, constructs the independent local random variables, and identifies the finite arithmetic distributions.
    \item \textbf{Theorems~\ref{Theorem:LimitingLaw}(a) and \ref{Theorem:Main}(a).}
    In Subsections~\ref{Subsection:RandomSeries} and \ref{Subsection:FullSupport}, we construct the random series and prove that its distribution function is continuous and strictly increasing.
    Subsections~\ref{Subsection:ArithmeticTail} and \ref{Subsection:ArithmeticIdentification} establish the arithmetic limiting law and deduce the density assertions.
    \item \textbf{Theorem~\ref{Theorem:Main}(d).} Subsection~\ref{Subsection:ExtremeBiases} establishes an exponential tail bound and applies it to extreme biases.
    \item \textbf{Theorems~\ref{Theorem:LimitingLaw}(b) and \ref{Theorem:Main}(b).} Subsection~\ref{Subsection:FourierInversion} computes the characteristic function and applies Fourier--Stieltjes inversion.
    \item \textbf{Theorem~\ref{Theorem:Main}(c).} Subsection~\ref{Subsection:TwinDensity} proves the conjectured twin-prime formula.
    \item \textbf{Theorem~\ref{Theorem:Singularity}.} Subsections~\ref{Subsection:ZeroOne} and \ref{Subsection:Liouville} use Kolmogorov's zero-one law and rational approximation to establish (a) for all convolution powers simultaneously. Subsection~\ref{Subsection:FourierDecay} proves (b).
    \item Appendix~\ref{Appendix:Notation} collects the principal notation.
\end{itemize}

\subsection{In honor of Florian Luca}
We hope that the reader will permit the author to speak for a moment in the first person. 
This paper is the long-delayed sequel to \cite{PRBPP1}, which I wrote with Florian Luca and Tim Schaaff (then an undergraduate student).
Our intention to continue the work is indicated by the title of that paper:  
``Primitive root biases for prime pairs {I}: {E}xistence and non-totality of biases.''
Sadly, Florian and I never proceeded with the sequel beyond producing a few notes that had languished undeveloped since at least September 2017. His untimely passing on July 28, 2026, spurred me to resume the project and bring it to completion.

I hesitate to attach Florian's name to this project for several reasons.  First, it would be awkward to praise him, as I do below, in a paper on which he is listed as a coauthor. Second, the paper has evolved to a point where nothing identifiable from our original notes remains: the argument and techniques are now totally different from those we had hastily sketched almost ten years ago. I would like to think that this is in part due to my growth as a number theorist over the intervening years, something for which Florian deserves much credit: he introduced me to many new ideas and techniques.  Lastly, although I would like to believe that this paper would meet with Florian's approval, I do not wish to presume too much.

I have had the honor of collaborating with Florian on eight papers
\cite{GarciaLuca, PRBPP1, PRM,GarciaKahoroLuca, GarciaLucaShiUdell,pQS,QFN,VPGKS}, the first of which was published in 2016.
My first encounter with Florian was perhaps typical: several experts in the field pointed me in his direction, declaring him to be a leading authority on a particular topic. In the course of writing \cite{VPGKS}, the need arose for some specific results about the divisibility properties of Lucas sequences.
Art Benjamin, Lenny Fukshansky, and others pointed me toward Florian, so I reached out to him via email.  Needless to say, Florian
knew exactly the result we needed and immediately provided its proof and several references.  This started a decade-long collaboration, conducted almost entirely via email.
Through him I learned of the Bateman--Horn conjecture, which greatly influenced me \cite{WIBHC, BHCHHA}.

I did not meet Florian in person until the 21st International Fibonacci Conference held in Claremont, California, in 2024.
He was as impressive in person as he was online.  I was always struck by Florian's speed and memory.
His knowledge was both broad and deep: he knew many obscure things unknown to others,
and he also understood difficult techniques at a deep and practiced level.  Florian would often send hastily written sketches of arguments. Invariably, once the dust had settled, his approach would work.  That is, Florian had an incredible instinct: he would instantly see the path, perhaps not in full detail because of the speed at which he worked, and his suggestions were always fundamentally correct.

The second (and last) time I saw Florian was at the Fibonacci Conference held in \.{I}stanbul on July 6--10, 2026, shortly before his death.  
I had no inkling that he was unwell, and he appeared in good spirits.   We talked about a new problem, quite unrelated to the present investigation,
and there was every indication that we would pick up the project after our travels.

Florian was always good about email.  He answered quickly, often within hours, regardless of where in the world he might be.  When he did not respond for several days, I wrote to him again.  No response.  My worst fears were confirmed when I received word of his passing soon after.

Florian was a world-class mathematician, a wonderful collaborator, and an exceptional mentor.  He will be missed by many, and certainly by me.

\medskip\noindent\textbf{Acknowledgments.}
We are indebted to Florian Luca for the fruitful discussions that led to \cite{PRBPP1}. We also acknowledge helpful conversations with ChatGPT (GPT-6.2), which proposed alternative approaches to some of our results.

\section{Arithmetic preliminaries and the random model}\label{Section:Finite}
In this section, we investigate the distribution of prime pairs in residue classes using the Bateman--Horn conjecture and Selberg's sieve. The totient product formula then provides a probabilistic model in which the contributions at distinct primes are independent. We identify the finite distributions of this model before passing to an infinite random series in Section~\ref{Section:Limit}.

\subsection{Admissible residues and the singular series}

We begin with some elementary congruence considerations that govern the distribution of prime pairs in residue
classes.  This permits us to determine the singular series in the corresponding application of the Bateman--Horn conjecture.

Fix an even integer $k \geq 2$. The number of residue classes modulo $q$ satisfying $n(n + k) \equiv 0 \pmod{q}$
is $1$ if $q \mid k$ and $2$ if $q \nmid k$. Thus, the local factors in the singular series for the
polynomials $n$ and $n+k$ are
\begin{equation*}
    \begin{cases}
        \dfrac{1-1/q}{(1-1/q)^2} = \dfrac{q}{q-1} &\text{if $q \mid k$},\\[12pt]
        \dfrac{1-2/q}{(1-1/q)^2} = 1 - \dfrac{1}{(q-1)^2} &\text{if $q \nmid k$}.
    \end{cases}
\end{equation*}
The corresponding Bateman--Horn constant
\phantomsection\label{Not:Ck}
\begin{equation*}
    C_k = \prod_{q \mid k}\frac{q}{q-1} \prod_{q \nmid k}\bigg(1-\frac{1}{(q-1)^2}\bigg)
\end{equation*}
is positive because $k$ is even and $\sum_q(q-1)^{-2} < \infty$.
The Bateman--Horn conjecture for fixed pairs of linear polynomials yields
\begin{equation}\label{eq:BHk}
    \pi_k(x) \, \sim \, C_k\frac{x}{(\log x)^2}
\end{equation}
as $x \to \infty$; see \cite[(7.2.1) \& (7.2.3)]{BHCHHA}.

We next describe the residue classes in which prime pairs can occur, apart from finitely many exceptions.
For a squarefree positive integer $M$, let
\phantomsection\label{Not:Admissible}
\begin{equation*}
    \A_k(M) = \{r \in \Z/M\Z : \gcd(r(r+k),M) = 1\}
\end{equation*}
denote the set of \emph{admissible} residues modulo $M$.
If $q$ is prime, then
\begin{equation*}
    \A_k(q) = (\Z/q\Z) \setminus \{0,-k\},
\end{equation*}
since $q \mid r(r+k)$ if and only if $r \equiv 0$
or $r \equiv -k \pmod{q}$.  Thus,
\begin{equation*}
    \#\A_k(q) =
    \begin{cases}
        q-1 & \text{if $q \mid k$},\\
        q-2 & \text{if $q \nmid k$}.
    \end{cases}
\end{equation*}
For $M > 1$, write $M = q_1q_2\cdots q_m$, in which
$q_1,q_2,\ldots,q_m$ are distinct primes.
Then $\gcd(r(r+k),M) = 1$ if and only if the residue of $r$
modulo $q_j$ belongs to $\A_k(q_j)$ for each $1 \leq j \leq m$.
Thus, the bijection furnished by the Chinese remainder
theorem restricts to a bijection
\begin{equation*}
    \A_k(M) \to \A_k(q_1) \times \A_k(q_2) \times \cdots \times\A_k(q_m)
\end{equation*}
given by
\begin{equation*}
    r \longmapsto (r\bmod q_1,~ r\bmod q_2,\ldots,~r\bmod q_m).
\end{equation*}
In particular,
\begin{equation}\label{eq:CRT}
    \#\A_k(M)
    = \prod_{q \mid M}\#\A_k(q)
    = \prod_{\substack{q \mid M\\q \mid k}}(q-1)
     \prod_{\substack{q \mid M\\q \nmid k}}(q-2).
\end{equation}
For $M = 1$, \eqref{eq:CRT} holds with empty products regarded as $1$.

Two observations are useful in what follows. For a squarefree positive integer $M$, if $p \in \P_k(x)$ and
$p\bmod M \notin \A_k(M)$, then some prime divisor $q$ of $M$ divides $p(p+k)$. Since $p$ and $p+k$ are prime,
we have $p = q$ or $p+k = q$. Thus,
\begin{equation}\label{eq:InadmissiblePairs}
    \#\{p \in \P_k(x):p\bmod M \notin \A_k(M)\} \leq 2\omega(M),
\end{equation}
in which $\omega(M)$ denotes the number of distinct prime divisors of $M$.
In particular, at most two prime pairs occur in inadmissible residue classes modulo a prime $q$.
Also, since the inadmissible residues modulo $q$ are $0$ and $-k$, we have
\begin{equation}\label{eq:SpecialResidues}
    1 \notin \A_k(q) \iff  q \mid (k+1)
    \qquad\text{and}\qquad
    1-k \notin \A_k(q) \iff  q \mid (k-1).
\end{equation}
Here and below, integers used as elements of $\Z/q\Z$ denote their residue classes.

\subsection{Prime pairs in residue classes}
We require two results concerning the distribution of prime pairs in residue classes. The first, conditional
on the Bateman--Horn conjecture, establishes asymptotic equidistribution for each fixed squarefree modulus.
The second, obtained from Selberg's sieve, provides an upper bound that is uniform over a suitable
range of prime moduli. The former enables us to determine the local contributions to the limiting distribution,
while the latter enables us to control the contributions from large prime divisors.

\begin{lemma}\label{Lemma:Local}
Assume the Bateman--Horn conjecture for fixed pairs of linear polynomials.
For each squarefree positive integer $M$ and every residue $r$ modulo $M$,
\begin{equation*}
    \lim_{x \to \infty}
    \frac{\#\{p \in \P_k(x):p \equiv r\pmod M\}}{\pi_k(x)}
    = \begin{cases}
        \dfrac{1}{\#\A_k(M)} & \text{if $r \in \A_k(M)$},\\[10pt]
        0 & \text{if $r \notin \A_k(M)$}.
    \end{cases}
\end{equation*}
\end{lemma}

\begin{proof}
Suppose that $r \notin \A_k(M)$. By \eqref{eq:InadmissiblePairs}, the number of prime pairs in this residue class is bounded independently of $x$.
Since $\pi_k(x) \to \infty$ under Bateman--Horn, the limit under consideration is zero.

Suppose that $r \in \A_k(M)$ and assume that $0 \leq r < M$.
The elements of $\P_k(x)$ congruent to $r$ modulo $M$ correspond to the integers
$0 \leq n \leq (x-r)/M$ such that $Mn+r$ and $Mn+r+k$ are prime. We apply the Bateman--Horn conjecture
to these two polynomials. For $q \nmid M$, the map $n \mapsto Mn+r$ is a bijection modulo $q$, so the local factor 
in the singular series is the same as for the polynomials $n$ and $n+k$. For $q \mid M$, the admissibility
of $r$ ensures that neither polynomial vanishes modulo $q$. Thus, the new local factor is $(1-1/q)^{-2}$;
the corresponding local factor in $C_k$ is
\begin{equation*}
    \frac{\#\A_k(q)/q}{(1-1/q)^2}.
\end{equation*}
The ratio of these local factors is $q/\#\A_k(q)$, so the singular series for $Mn+r$ and $Mn+r+k$ is
\begin{equation*}
    C_k\prod_{q \mid M}\frac{q}{\#\A_k(q)}
    = C_k\frac{\prod_{q \mid M}q}
              {\prod_{q \mid M}\#\A_k(q)}
    = \frac{C_k M}{\#\A_k(M)},
\end{equation*}
in which the last equality follows from \eqref{eq:CRT} since $M$ is squarefree. In particular, the pair of linear polynomials is admissible.
Since $M$ and $r$ are fixed as $x \to \infty$, the
Bateman--Horn conjecture and \eqref{eq:BHk} yield
\begin{align*}
    \#\{p \in \P_k(x):p \equiv r\pmod M\}
    &\sim \frac{C_k M}{\#\A_k(M)} \cdot \frac{x/M}{(\log(x/M))^2}\\
    &\sim \frac{C_k}{\#\A_k(M)} \cdot \frac{x}{(\log x)^2}\\
    &\sim \frac{\pi_k(x)}{\#\A_k(M)}. \qedhere
\end{align*}
\end{proof}

In what follows, the constants in $\ll$ and $O$ are absolute; subscripts indicate any dependencies.
For positive quantities, $f \asymp g$ means $f \ll g \ll f$.

\begin{lemma}\label{Lemma:Sieve}
As $x \to \infty$, uniformly for primes $3 \leq q \leq x^{1/3}$ and all integers $r$,
\begin{equation}\label{eq:Sieve}
    \#\{p \in \P_k(x):p \equiv r\pmod q\} \ll_k \frac{x}{q(\log x)^2}.
\end{equation}
\end{lemma}

\begin{proof}
If $r \notin \A_k(q)$, then \eqref{eq:InadmissiblePairs} gives
\begin{equation*}
    \#\{p \in \P_k(x):p \equiv r\pmod q\} \leq 2 \ll \frac{x}{q(\log x)^2},
\end{equation*}
uniformly in the indicated range, since $x/(q(\log x)^2) \geq x^{2/3}/(\log x)^2 \to \infty$.
Thus, we may suppose that $r \in \A_k(q)$.
We use the upper-bound form of Selberg's sieve in
\cite[Thm.~3.13, p.~97]{MontgomeryVaughan}.
For an integer $N \geq 4$ and each prime $\ell \leq N$, let $\B(\ell)$
be the union of $w(\ell)$ distinct residue classes
modulo $\ell$, where $0 \leq w(2) \leq 1$ and
$0 \leq w(\ell) \leq 2$ for odd primes. Let
\begin{equation*}
    \B = \bigcup_{\ell \leq N}\B(\ell).
\end{equation*}
Taking the interval $(0,N]$ in the cited theorem,
we obtain
\begin{equation*}
    \#\big(\{1,2,\ldots,N\}\setminus\B\big)
    \ll \frac{N}{(\log N)^2}
    \prod_{\ell \leq N}
    \frac{1-w(\ell)/\ell}{(1-1/\ell)^2}.
\end{equation*}
The implied constant is absolute; in particular, it is
independent of the choice of excluded residue classes.

Suppose now that $\S \subseteq \{1,2,\ldots,N\}$ avoids
$w(\ell)$ residue classes modulo each prime
$\ell \leq \sqrt{N}$. Take $\B(\ell)$ to be the
union of these excluded residue classes for
$\ell \leq \sqrt{N}$ and take $\B(\ell) = \varnothing$
for $\sqrt{N} < \ell \leq N$. Thus,
$\S \subseteq \{1,2,\ldots,N\}\setminus\B$
and $w(\ell) = 0$ for $\sqrt{N} < \ell \leq N$.
The preceding estimate therefore yields
\begin{equation*}
    \#\S \ll \frac{N}{(\log N)^2}
    \prod_{\ell \leq \sqrt{N}}
    \frac{1-w(\ell)/\ell}{(1-1/\ell)^2}
    \prod_{\sqrt{N} < \ell \leq N}
    \left(1-\frac{1}{\ell}\right)^{-2}.
\end{equation*}
By Mertens' product theorem \cite[Thm.~2.7(e)]{MontgomeryVaughan},
\begin{equation*}
    \prod_{\sqrt{N} < \ell \leq N}
    \left(1-\frac{1}{\ell}\right)^{-2}
    =
    \left(
        \frac{\prod_{\ell \leq \sqrt{N}}(1-1/\ell)}
             {\prod_{\ell \leq N}(1-1/\ell)}
    \right)^2
    \sim \left(\frac{\log N}{\log\sqrt{N}}\right)^2
    = 4.
\end{equation*}
Absorbing this bounded factor into the implied constant,
we obtain
\begin{equation}\label{eq:Selberg}
    \#\S \ll \frac{N}{(\log N)^2}
    \prod_{\ell \leq \sqrt{N}}
    \frac{1-w(\ell)/\ell}{(1-1/\ell)^2}.
\end{equation}

We may assume that $0 \leq r < q$. Let $N = \lfloor(x-r)/q\rfloor$ and consider the integers
$0 \leq n \leq N$ such that $qn+r$ and $qn+r+k$ are prime.
If $n > \sqrt{N}$, then both primes exceed $\sqrt{N}$.
Thus, with at most $O(\sqrt{N})$ exceptions, these integers avoid the residue classes modulo each
prime $\ell \leq \sqrt{N}$ on which $(qn+r)(qn+r+k)$ vanishes.
We take $\S$ to be the set of these integers with $n > \sqrt{N}$.

For $\ell \neq q$, the map $n \mapsto qn+r$ is a bijection
modulo $\ell$. The permissible residue classes for $n$
are precisely those mapped into $\A_k(\ell)$, so the number
of forbidden residue classes is $w(\ell) = \ell-\#\A_k(\ell)$.
For $\ell = q$, every residue class for $n$ is permissible
because $r \in \A_k(q)$. Consequently,
\begin{equation*}
    w(\ell) =
    \begin{cases}
        0 & \text{if $\ell = q$},\\
        1 & \text{if $\ell \neq q$ and $\ell \mid k$},\\
        2 & \text{if $\ell \nmid kq$}.
    \end{cases}
\end{equation*}
Since $k$ is even and $q$ is odd, $w(2) = 1$.

For $\ell \neq q$, the local factor in \eqref{eq:Selberg} equals the corresponding local factor in $C_k$.
This factor is $\ell/(\ell-1)$ if $\ell \mid k$ and is at most $1$ otherwise.
For $\ell = q$, the local factor is $(1-1/q)^{-2} \leq 9/4$. Consequently,
\begin{equation*}
    \prod_{\ell \leq \sqrt{N}}
    \frac{1-w(\ell)/\ell}{(1-1/\ell)^2}
    \leq \frac{9}{4}\prod_{\ell \mid k}\frac{\ell}{\ell-1}
    \ll_k 1.
\end{equation*}
Since at most $\lfloor\sqrt{N}\rfloor+1$ integers were
excluded from $\S$, applying \eqref{eq:Selberg} yields
\begin{equation*}
    \#\{p \in \P_k(x):p \equiv r\pmod q\}
    \leq \#\S+\lfloor\sqrt{N}\rfloor+1
    \ll_k \frac{N}{(\log N)^2}+\sqrt{N}
    \ll_k \frac{N}{(\log N)^2}.
\end{equation*}
Since $N = x/q+O(1)$ and $q \leq x^{1/3}$, we have $N \asymp x/q$ and $\log N \asymp \log x$ uniformly in $q$ and $r$ as $x \to \infty$.
Consequently, 
\begin{equation*}
    \#\{p \in \P_k(x):p \equiv r\pmod q\}
    \ll_k \frac{x}{q(\log x)^2}. \qedhere
\end{equation*}
\end{proof}

\subsection{Local weights and finite sums}\label{Subsection:LocalWeights}
The totient product formula $\ph(n)/n = \prod_{q \mid n}(1 - 1/q)$ permits one to express the logarithm of a prime-pair totient quotient 
$\ph(p-1) / \ph(p+k-1)$ as a sum of contributions from individual primes, together with a term that tends to zero as $p \to \infty$.
Each such contribution depends only on the residue of $p$ modulo $q$.  Lemma~\ref{Lemma:Local} 
helps determine the asymptotic frequencies of any finite collection of these contributions.

For each prime $q$, define
\begin{equation}\label{eq:aq}
    a_q 
    = \log \frac{q}{q-1}
    = -\log\bigg(1-\frac{1}{q}\bigg).
\end{equation}
The product formula for the totient function provides
\begin{equation}\label{eq:TotientSumLog}
    \log \frac{\ph(n)}{n}
    = \log\prod_{q \mid n}\bigg(1-\frac{1}{q}\bigg)
    = \sum_{q \mid n} \log\bigg(1-\frac{1}{q}\bigg)
    = -\sum_{q \mid n}a_q
\end{equation}
for every positive integer $n$.
\phantomsection\label{Not:Indicator}
For a condition $A$, let $\1_A$ denote its indicator function: its value is $1$ if $A$ holds and $0$ otherwise.
For each $p \in \P_k(x)$,
\begin{align}
    \log \frac{\ph(p-1)}{\ph(p+k-1)}
    &= \log \frac{\ph(p-1)}{p-1}
      -\log \bigg( \frac{\ph(p+k-1)}{p+k-1} \bigg)
      +\log \bigg( \frac{p-1}{p+k-1} \bigg) \nonumber\\
    &= -\sum_{q \mid (p-1)} \!\!\!\! a_q
      \,\,\,\,+ \sum_{q \mid (p+k-1)} \!\!\!\!a_q
      \,\,+\,\,\log \bigg( \frac{p-1}{p+k-1} \bigg) \nonumber\\
    &= \sum_{q \geq 3}a_q
      \big(\1_{q \mid (p+k-1)}-\1_{q \mid (p-1)}\big)
      -\log\left(1+\frac{k}{p-1}\right).\label{eq:Ratio}
\end{align}
Since $k$ is positive and even, $p = 2$ is impossible and both $p$ and $p+k$ are odd.
Consequently, $p-1$ and $p+k-1$ are even, so the contributions from $q = 2$ cancel. 
Moreover, only finitely many summands are nonzero for each fixed $p$.

For each $y \geq 3$, define the truncated sum
\begin{equation}\label{eq:Truncations}
    L_{k,y}(p) = \sum_{3 \leq q \leq y}a_q
    \big(\1_{q \mid (p+k-1)}-\1_{q \mid (p-1)}\big).
\end{equation}
Since
\begin{equation*}
    \1_{q \mid (p+k-1)}-\1_{q \mid (p-1)}
    =
    \begin{cases}
        1 & \text{if $q \nmid k$ and $p \equiv 1-k\pmod q$},\\
        -1 & \text{if $q \nmid k$ and $p \equiv 1\pmod q$},\\
        0 & \text{otherwise},
    \end{cases}
\end{equation*}
the summand at $q$ in \eqref{eq:Truncations} depends only
on $p$ modulo $q$. It takes values in $\{-a_q,0,a_q\}$.

For each odd prime $q$ and each value $v \in \{-a_q,0,a_q\}$, we assign a weight equal to
the proportion of admissible residues modulo $q$ that
yield the contribution $v$:
\begin{equation}\label{eq:LocalWeightDefinition}
    w_{q,k}(v) = \frac{\#\{r \in \A_k(q):
        a_q(\1_{r = 1-k}-\1_{r = 1}) = v\}}{\#\A_k(q)},
\end{equation}
in which the equalities in the subscripts are taken modulo $q$.
Under Bateman--Horn, Lemma~\ref{Lemma:Local} ensures that these weights
are the asymptotic relative frequencies of the corresponding contributions.

If $q \mid k$, then the summand vanishes identically.
If $q \nmid k$, then the distinct residues $1$ and $1-k$
yield the contributions $-a_q$ and $+a_q$, respectively.
The admissibility of these two residues is determined by \eqref{eq:SpecialResidues}.
Since $\#\A_k(q) = q-2$ when $q \nmid k$, we obtain the
following local weights $w_{q,k}(\cdot)$:
\begin{equation}\label{eq:Local}
\begin{array}{c|ccc}
 &-a_q&0&+a_q\\ \hline
 q \mid k&0&1&0\\[3pt]
 q \mid (k-1)&\frac{1}{q-2}&\frac{q-3}{q-2}&0\\[6pt]
 q \mid (k+1)&0&\frac{q-3}{q-2}&\frac{1}{q-2}\\[6pt]
 q \nmid k(k^2-1)&\frac{1}{q-2}&\frac{q-4}{q-2}&\frac{1}{q-2}
\end{array}
\end{equation}
The four cases are mutually exclusive and exhaustive for odd
primes; the last case occurs only for $q \geq 5$.
By construction, the weights are nonnegative and satisfy
\begin{equation}\label{eq:WeightSum}
    w_{q,k}(-a_q)+w_{q,k}(0)+w_{q,k}(a_q) = 1.
\end{equation}

We next realize these weights as probabilities. For each fixed $k$, take the countable product of the finite probability spaces $\{-a_q,0,a_q\}$, indexed by the odd primes, with masses given by \eqref{eq:Local}. The coordinate random variables $X_{q,k}$ are independent and satisfy
\begin{equation}\label{eq:RandomLocal}
    \PP(X_{q,k} = v) = w_{q,k}(v),
\end{equation}
in which $v \in \{-a_q,0,a_q\}$.
Here and below, $\PP$ and $\EE$ denote probability and expectation on the probability space under consideration. We use standard facts about countable product measures, independence, expectations, and almost sure convergence; see \cite{BillingsleyMeasure}. In particular, random variables measurable with respect to disjoint, possibly infinite, sets of coordinates are independent.

For $y \geq 3$, let
\begin{equation}\label{eq:RandomHead}
    S_{k,y} = \sum_{3 \leq q \leq y} X_{q,k}
    \qquad\text{and}\qquad
    F_{k,y}(u) = \PP(S_{k,y} \leq u).
\end{equation}
Independence ensures that for any fixed choice of values $v_q \in \{-a_q,0,a_q\}$,
\begin{equation}\label{eq:ConfigurationProbability}
    \PP(X_{q,k} = \text{$v_q$  for all $3 \leq q \leq y$})
    = \prod_{3 \leq q \leq y}w_{q,k}(v_q).
\end{equation}

\begin{lemma}\label{Lemma:Truncation}
Assume the Bateman--Horn conjecture for fixed pairs of linear polynomials. For every fixed $y \geq 3$ and $u \in \R$,
\begin{equation}\label{eq:FiniteArithmetic}
    \lim_{x \to \infty}\frac{\#\{p \in \P_k(x):L_{k,y}(p) \leq u\}}{\pi_k(x)} = F_{k,y}(u).
\end{equation}
\end{lemma}

\begin{proof}
Let $M$ be the product of the odd primes not exceeding $y$ and choose a prime $p$ uniformly from $\P_k(x)$. Lemma~\ref{Lemma:Local} ensures that the distribution of $p$ modulo $M$ tends to the uniform distribution on $\A_k(M)$, with zero limiting mass on inadmissible residues. The Chinese remainder bijection used to establish \eqref{eq:CRT} identifies the uniform distribution on $\A_k(M)$ with the product of the uniform distributions on $\A_k(q)$ for $q \mid M$.
Under this product distribution, \eqref{eq:LocalWeightDefinition} ensures that the contribution $$a_q(\1_{p \equiv 1-k\pmod q}-\1_{p \equiv 1\pmod q})$$ has law \eqref{eq:RandomLocal}; the contributions for distinct $q$ are independent. Therefore, their sum has the distribution of $S_{k,y}$. Since there are only finitely many possible residue vectors, convergence of their individual probabilities implies convergence of the probability of any event determined by these residues. Applying this to $L_{k,y}(p)\leq u$ gives \eqref{eq:FiniteArithmetic}.
\end{proof}

\section{The limiting distribution}\label{Section:Limit}
In this section, we construct an absolutely convergent random series whose partial sums are given by \eqref{eq:RandomHead}, prove that its distribution function is continuous and strictly increasing, and identify its arithmetic meaning. We then establish the extreme-bias estimates in Theorem~\ref{Theorem:Main}(d).

\subsection{The random series and its tails}\label{Subsection:RandomSeries}
Since $\log(1+t)<t$ for $t>0$, we have
\begin{equation}\label{eq:AqLogq}
    a_q = \log\bigg(1 + \frac{1}{q-1}\bigg) < \frac{1}{q-1}.
\end{equation}
By \eqref{eq:Local}, \eqref{eq:RandomLocal}, and \eqref{eq:AqLogq}, it follows that
\begin{equation}\label{eq:EXQK}
    \EE|X_{q,k}| = a_q\big(w_{q,k}(-a_q)+w_{q,k}(a_q)\big)
    \leq \frac{2}{(q-1)(q-2)}.
\end{equation}
Tonelli's theorem and a telescoping-sum argument give
\begin{equation}\label{eq:HeadMoment}
    \EE\bigg(\sum_{q \geq 3}|X_{q,k}|\bigg)
    \leq 2\sum_{n=3}^{\infty}\bigg(\frac{1}{n-2}-\frac{1}{n-1}\bigg) = 2.
\end{equation}
In particular, the series converges absolutely almost surely. Define
\begin{equation}\label{eq:RandomSeries}
    S_k = \sum_{q \geq 3}X_{q,k}
    \qquad \text{and} \qquad
    T_{k,y} = \sum_{q > y}X_{q,k} 
\end{equation}
for $y \geq 3$. Each of the series in \eqref{eq:RandomSeries} is defined to be zero on its own exceptional null set where absolute convergence fails. Thus, $S_k=S_{k,y}+T_{k,y}$ almost surely. The partial sum $S_{k,y}$ and the tail $T_{k,y}$ depend on disjoint sets of coordinates and are therefore independent. The distribution function and law of $S_k$ are denoted by
\begin{equation}\label{eq:LimitLaw}
    F_k(u) = \PP(S_k \leq u)
    \qquad \text{and} \qquad \mu_k(B) = \PP(S_k \in B)
\end{equation}
for $u \in \R$ and Borel sets $B \subseteq \R$. Thus, $\mu_k$ is the Lebesgue--Stieltjes measure associated with $F_k$. This construction does not require the Bateman--Horn conjecture.

\begin{lemma}\label{Lemma:TailMoment}
For every $y \geq 3$ and $\eta > 0$,
\begin{equation}\label{eq:L1tail}
    \EE|T_{k,y}| \leq \frac{2}{\lfloor y\rfloor-1}
    \qquad \text{and} \qquad
    \PP(|T_{k,y}| \geq \eta) \leq \frac{2}{\eta(\lfloor y\rfloor-1)}.
\end{equation}
In particular, $S_{k,y} \to S_k$ almost surely and in $L^1$ as $y \to \infty$. Moreover, $\EE|S_k| \leq 2$.
\end{lemma}

\begin{proof}
The triangle inequality, \eqref{eq:EXQK}, and Tonelli's theorem ensure that
\begin{equation*}
    \EE|T_{k,y}|
    \leq \sum_{q > y}\EE|X_{q,k}|
    \leq 2\sum_{n > y}\frac{1}{(n-1)(n-2)}
    = \frac{2}{\lfloor y\rfloor-1}.
\end{equation*}
Markov's inequality gives the probability estimate in \eqref{eq:L1tail}. The first estimate gives $L^1$ convergence, while \eqref{eq:HeadMoment} gives almost sure absolute convergence and $\EE|S_k| \leq 2$.
\end{proof}

\subsection{Continuity and strict monotonicity}\label{Subsection:FullSupport}
For quantitative concentration estimates for additive functions on shifted primes, see Elliott \cite{ElliottConcentration} and Tenenbaum \cite{TenenbaumNote}. Our model only requires a qualitative bound on the largest atom of a finite sum. The key observation is the rational independence of the local logarithms.

\begin{lemma}\label{Lemma:Concentration}
The $a_q$, indexed by the primes, are linearly independent over $\Q$. Moreover, the law of $S_k$ has no atoms, and $F_{k,y}$ converges uniformly to $F_k$ on $\R$.
\end{lemma}

\begin{proof}
After clearing denominators in a nontrivial rational relation $\sum_q e_q a_q = 0$, the coefficients $e_q$ may be assumed to be integers, only finitely many nonzero. Exponentiating gives $\prod_q q^{e_q} = \prod_q(q-1)^{e_q}$. If $Q$ is the largest prime with $e_Q \neq 0$, the $Q$-adic valuations of the two sides are $e_Q$ and zero, respectively, a contradiction.

Different choices $v_q\in\{-a_q,0,a_q\}$ yield different finite sums: equality of two such sums would give a nontrivial integer relation among the $a_q$ with coefficients in $\{-2,-1,0,1,2\}$, contradicting their $\Q$-linear independence. 
By \eqref{eq:ConfigurationProbability} and \eqref{eq:Local},
\begin{equation*}
    \max_{s \in \R}\PP(S_{k,y} = s)
    = \prod_{3 \leq q \leq y}
        \max_{v \in \{-a_q,0,a_q\}}w_{q,k}(v)
    \leq \prod_{\substack{5 \leq q \leq y\\ q \nmid k}}
        \bigg(1-\frac{1}{q-2}\bigg).
\end{equation*}
Since $\sum_q 1/q$ diverges and $1-t \leq e^{-t}$, the right side tends to zero as $y \to \infty$.

Let $\mu$ and $\nu$ denote the laws of $S_{k,y}$ and $T_{k,y}$, respectively. By independence, their joint law is $\mu \times \nu$.
For every $u \in \R$, Fubini's theorem yields
\begin{align*}
    \PP(S_k = u)
    &= \PP(S_{k,y} + T_{k,y} = u)
    = \int_{\R}\int_{\R}
        \1_{\{s+t=u\}}\,d\mu(s)\,d\nu(t)\\
    &= \int_{\R}\mu(\{u-t\})\,d\nu(t)
    = \int_{\R}\PP(S_{k,y} = u-t)\,d\nu(t)\\
    &\leq \max_{s \in \R}\PP(S_{k,y} = s).
\end{align*}
Letting $y \to \infty$ proves that $S_k$ has no atoms, so $F_k$ is continuous. 
Since $S_{k,y} \to S_k$ almost surely, we also have convergence in law. 
Thus, \cite[Prob.~14.8(c)]{BillingsleyMeasure} ensures that
\begin{equation*}
    \sup_{u \in \R}|F_{k,y}(u)-F_k(u)| \to 0. \qedhere
\end{equation*}
\end{proof}

\begin{lemma}\label{Lemma:FullSupport}
The distribution function $F_k$ is strictly increasing on $\R$.
\end{lemma}

\begin{proof}
Fix $u \in \R$ and $\eta > 0$. Let $y_0 \geq 5$ be so large that every prime divisor of $k(k^2-1)$ is at most $y_0$, 
\begin{equation*}
\text{$a_q < \eta/2$ for $q > y_0$}
\qquad \text{and} \qquad
\frac{2}{\lfloor y_0\rfloor-1} < \frac{\eta}{4}.
\end{equation*}
Let $s_0$ be a value of $S_{k,y_0}$ having positive probability. For every prime $q > y_0$, both $a_q$ and $-a_q$ occur with positive probability by \eqref{eq:Local}. Moreover, $\sum_{q > y_0} a_q = \infty$ since $a_q = -\log(1 - 1/q) \geq 1/q$ and the sum of the reciprocals of the primes diverges.

We claim that there exist $y\geq y_0$ and $s\in\R$ such that
\begin{equation}\label{eq:ApproximateTarget}
    |s-u|<\frac{\eta}{2}
    \qquad\text{and}\qquad
    \PP(S_{k,y}=s)>0.
\end{equation}
If $s_0=u$, let $y=y_0$ and $s=s_0$. Otherwise, let $\epsilon \in \{-1,1\}$ denote the sign of $u-s_0$
and let $q_1 < q_2 < \ldots$ be the primes exceeding $y_0$. By the divergence of
$\sum_{q>y_0}a_q$, there is a least positive integer $m$ such that
\begin{equation*}
    \sum_{j=1}^{m}a_{q_j}\geq |u-s_0|.
\end{equation*}
The minimality of $m$ ensures that
\begin{equation*}
    \sum_{j=1}^{m-1}a_{q_j}
    < |u-s_0|
    \leq \sum_{j=1}^{m}a_{q_j}.
\end{equation*}
Then our choice of $y_0$ yields
\begin{equation*}
    0\leq \sum_{j=1}^{m}a_{q_j}-|u-s_0|
    <a_{q_m}<\frac{\eta}{2}.
\end{equation*}
Let
\begin{equation*}
    y=q_m
    \qquad\text{and}\qquad
    s=s_0+\epsilon\sum_{j=1}^{m}a_{q_j}.
\end{equation*}
Since $u-s_0=\epsilon|u-s_0|$, it follows that
\begin{equation*}
    |s-u|
    =\bigg|\sum_{j=1}^{m}a_{q_j}-|u-s_0|\bigg|
    <\frac{\eta}{2}.
\end{equation*}
Then the independence of $S_{k,y_0}$ and $X_{q_1,k},X_{q_2,k},\ldots,X_{q_m,k}$ yields
\begin{align}
    \PP(S_{k,y}=s)
    &\geq \PP\big(S_{k,y_0}=s_0,\,
        X_{q_j,k}=\epsilon a_{q_j}
        \text{ for } 1\leq j\leq m\big) \nonumber \\
    &=\PP(S_{k,y_0}=s_0)
        \prod_{j=1}^{m}\PP(X_{q_j,k}=\epsilon a_{q_j}) \nonumber \\
    &=\PP(S_{k,y_0}=s_0)
        \prod_{j=1}^{m}\frac{1}{q_j-2}>0. \label{eq:PSkPos}
\end{align}
This establishes \eqref{eq:ApproximateTarget}.

Our choice of $y_0$ and \eqref{eq:L1tail} ensure that
\begin{equation}\label{eq:HalfPT}
    \PP(|T_{k,y}| \geq \eta/2)
    \leq \frac{4}{\eta(\lfloor y\rfloor-1)} < \frac{1}{2}.
\end{equation}
Consequently, $\PP(|T_{k,y}|<\eta/2)>1/2$.

Recall that $|s-u|<\eta/2$ by \eqref{eq:ApproximateTarget} and that $S_k=S_{k,y}+T_{k,y}$ almost surely.
On the event $\{S_{k,y}=s\}\cap\{|T_{k,y}|<\eta/2\}$, we have
\begin{align*}
    |S_k-u|
    &= |S_{k,y}+T_{k,y}-u|
    \leq |S_{k,y}-u|+|T_{k,y}|\\
    &= |s-u|+|T_{k,y}|
    < \frac{\eta}{2}+\frac{\eta}{2}=\eta
\end{align*}
almost surely. Thus, up to an event of probability zero,
\begin{equation*}
    \{S_{k,y}=s\}\cap\{|T_{k,y}|<\eta/2\}
    \subseteq \{|S_k-u|<\eta\}.
\end{equation*}
Since $S_{k,y}$ and $T_{k,y}$ are independent, the two events in the intersection above are independent. 
Then \eqref{eq:ApproximateTarget} and \eqref{eq:HalfPT} give
\begin{align*}
    \mu_k((u-\eta,u+\eta))
    &= \PP(S_k\in(u-\eta,u+\eta))
    = \PP(|S_k-u|<\eta)\\
    &\geq \PP\big(\{S_{k,y}=s\}\cap\{|T_{k,y}|<\eta/2\} \big)\\
    &= \PP(S_{k,y}=s)\PP(|T_{k,y}|<\eta/2)\\
    &> \frac{1}{2}\PP(S_{k,y}=s)>0.
\end{align*}
Since $u\in\R$ and $\eta>0$ were arbitrary, every nonempty
open interval has positive $\mu_k$-measure. Thus, $\mu_k$
has full support on $\R$, so $F_k$ is strictly increasing.  Indeed, 
\begin{equation*}
    F_k(b)-F_k(a)
    = \mu_k((-\infty,b])-\mu_k((-\infty,a])
    = \mu_k((a,b])
    \geq \mu_k((a,b))>0
\end{equation*}
whenever $a < b$.
\end{proof}

This completes the construction of the continuous, strictly increasing distribution function $F_k$ in Theorem~\ref{Theorem:LimitingLaw}.

\subsection{Control of the arithmetic tail}\label{Subsection:ArithmeticTail}
To prove Theorem~\ref{Theorem:LimitingLaw}(a), we require an arithmetic counterpart to the
random tail estimate. The uniform bound furnished by Lemma~\ref{Lemma:Sieve} enables us to control the
contributions from large prime divisors.

\begin{lemma}\label{Lemma:TailThing}
Assume the Bateman--Horn conjecture for fixed pairs of linear polynomials.
For each fixed $y \geq 5$,
\begin{equation}\label{eq:tail}
    \limsup_{x \to \infty}\frac{1}{\pi_k(x)}
    \sum_{p \in \P_k(x)}
    \left|\log \frac{\ph(p-1)}{\ph(p+k-1)}-L_{k,y}(p)\right|
    \ll_k \frac{1}{y}.
\end{equation}
The implied constant depends only on $k$.
\end{lemma}

\begin{proof}
By \eqref{eq:Ratio} and the triangle inequality,
\begin{equation*}
    \left|\log \frac{\ph(p-1)}{\ph(p+k-1)}-L_{k,y}(p)\right|
    \,\, \leq \sum_{\substack{q > y\\q \mid (p-1)}}a_q
        +\sum_{\substack{q > y\\q \mid (p+k-1)}}a_q
        +\log\left(1+\frac{k}{p-1}\right).
\end{equation*}
We estimate the sum of the right side over $p \in \P_k(x)$, treating separately the contributions
from primes $y < q \leq x^{1/3}$, primes $q > x^{1/3}$, and the logarithmic correction term. 
Since $y$ is fixed, we may assume that $x$ is so large that $x^{1/3} \geq y$.

First consider the primes $y < q \leq x^{1/3}$.
The conditions $q \mid (p-1)$ and $q \mid (p+k-1)$ are equivalent to $p \equiv 1\pmod q$ and $p \equiv 1-k\pmod q$, respectively.
Interchanging the finite sums over $p$ and $q$ and
applying Lemma~\ref{Lemma:Sieve} to both residue classes, we obtain
\begin{align*}
    &\sum_{p \in \P_k(x)}
    \bigg(
        \sum_{\substack{y < q \leq x^{1/3}\\q \mid (p-1)}}a_q
        +\sum_{\substack{y < q \leq x^{1/3}\\q \mid (p+k-1)}}a_q
    \bigg)\\
    &\qquad =
    \sum_{y < q \leq x^{1/3}}a_q
    \Big(
        \#\{p \in \P_k(x):p \equiv 1\pmod q\}\\
        &\qquad\qquad\quad +\#\{p \in \P_k(x):p \equiv 1-k\pmod q\}
    \Big)\\
    &\qquad \ll_k
    \frac{x}{(\log x)^2}
        \sum_{y < q \leq x^{1/3}}\frac{a_q}{q}\\
    &\qquad \ll_k
    \frac{x}{(\log x)^2}
        \sum_{n > y}\frac{1}{n(n-1)} && ( \text{by \eqref{eq:AqLogq}}) \\
    &\qquad \ll_k \frac{x}{y(\log x)^2}.
\end{align*}

Next consider the primes $q > x^{1/3}$. Each of $p-1$
and $p+k-1$ has at most three distinct prime divisors
exceeding $x^{1/3}$ for sufficiently large $x$ since the
product of four such primes would exceed $x^{4/3} > x+k$.
Moreover, \eqref{eq:AqLogq} gives
\begin{equation*}
    a_q \leq \frac{1}{q-1} \ll x^{-1/3}
\end{equation*}
for every such prime. Consequently,
\begin{equation*}
    \sum_{p \in \P_k(x)}
    \bigg(
        \sum_{\substack{q > x^{1/3}\\q \mid (p-1)}}a_q
        +\sum_{\substack{q > x^{1/3}\\q \mid (p+k-1)}}a_q
    \bigg)
    \ll \frac{\pi_k(x)}{x^{1/3}}.
\end{equation*}

Finally, since $\log(1+t) \leq t$ for $t \geq 0$, we have
\begin{equation*}
    \sum_{p \in \P_k(x)} \log\left(1+\frac{k}{p-1}\right)
    \leq k\sum_{p \in \P_k(x)}\frac{1}{p-1}
    \leq k\sum_{1 \leq n \leq x}\frac{1}{n}
    \ll_k \log x.
\end{equation*}

Combining these three estimates and dividing by $\pi_k(x)$, we conclude that
\begin{align*}
    \frac{1}{\pi_k(x)}\sum_{p \in \P_k(x)}
    \left|\log \frac{\ph(p-1)}{\ph(p+k-1)}-L_{k,y}(p)\right|
    & \ll_k
    \frac{x}{y\pi_k(x)(\log x)^2}
    +\frac{1}{x^{1/3}}
    +\frac{\log x}{\pi_k(x)}\\
    & \ll_k
    \frac{1}{y}
    +\frac{1}{x^{1/3}}
    +\frac{(\log x)^3}{x}.
\end{align*}
{The last inequality follows from the Bateman--Horn asymptotic
\eqref{eq:BHk}. Taking the upper limit as $x \to \infty$ with
$y$ fixed gives \eqref{eq:tail}.}
\end{proof}

\subsection{Identification of the arithmetic distribution}\label{Subsection:ArithmeticIdentification}
In this subsection, we prove Theorems~\ref{Theorem:LimitingLaw}(a) and \ref{Theorem:Main}(a).
Recall the weak convergence criteria in \cite[Thm.~25.8]{BillingsleyMeasure}. In particular, convergence of expectations against every bounded Lipschitz function suffices for convergence in distribution on $\R$. Indeed, for $u\in\R$ and $\eta>0$, one can bound $\1_{(-\infty,u]}$ below and above by bounded piecewise-linear Lipschitz functions: the lower function decreases linearly from $1$ to $0$ on $[u-\eta,u]$, and the upper function does so on $[u,u+\eta]$, both being constant outside their respective transition intervals. If $G_x$ and $G$ are the distribution functions under consideration, convergence of expectations against these two functions gives
\begin{equation*}
    G(u-\eta)\leq\liminf_{x\to\infty}G_x(u)
    \leq\limsup_{x\to\infty}G_x(u)\leq G(u+\eta).
\end{equation*}
Letting $\eta\downarrow0$ establishes convergence at every continuity point of $G$.

For $x$ with $\pi_k(x)>0$, choose a prime $P_x$ uniformly from $\P_k(x)$ and let
\begin{equation}\label{eq:ArithmeticRandom}
    Z_{k,x} = \log\frac{\ph(P_x-1)}{\ph(P_x+k-1)}.
\end{equation}
Under Bateman--Horn, $\pi_k(x)>0$ for all sufficiently large $x$ by \eqref{eq:BHk}.

\begin{lemma}\label{Lemma:ArithmeticDistribution}
Assume the Bateman--Horn conjecture for fixed pairs of admissible linear polynomials. Then \eqref{eq:Main} holds for every $u \in \R$.
\end{lemma}

\begin{proof}
Since $P_x$ is chosen uniformly from $\P_k(x)$, we have
\begin{equation*}
    \PP(Z_{k,x}\leq u) = \frac{\#\big\{p \in \P_k(x):\log  ( \ph(p-1) / \ph(p+k-1) ) \leq u\big\}}{\pi_k(x)}.
\end{equation*}
Since $F_k$ is continuous on $\R$, to establish \eqref{eq:Main} it suffices to prove that $Z_{k,x}$
converges in distribution to $S_k$.
Let $f:\R\to\R$ be bounded and Lipschitz, with Lipschitz constant $C$.
For each fixed $y \geq 5$, the triangle inequality yields
\begin{align*}
    |\EE f(Z_{k,x}) - \EE f(S_k)|
    &\leq C\EE|Z_{k,x}-L_{k,y}(P_x)|
     + |\EE f(L_{k,y}(P_x))-\EE f(S_{k,y})|\\
    &\qquad + C\EE|S_{k,y}-S_k|.
\end{align*}
Expectations involving $P_x$ are taken on the finite uniform probability space of prime pairs, while those involving $S_k$ and $S_{k,y}$ are taken on the product probability space. By Lemma~\ref{Lemma:TailThing}, the limit superior of the first term as $x\to\infty$ is $O_k(C/y)$. Lemma~\ref{Lemma:Truncation} gives convergence in distribution of $L_{k,y}(P_x)$ to $S_{k,y}$, so the second term tends to zero. Then \eqref{eq:L1tail} ensures that the third term is at most $2C/(\lfloor y\rfloor-1)$. Taking the limit superior as $x\to\infty$ and then letting $y\to\infty$ yields
\begin{equation*}
    \lim_{x \to \infty}\EE f(Z_{k,x}) = \EE f(S_k).
\end{equation*}
Thus, $Z_{k,x}\to S_k$ in distribution, and hence the continuity of $F_k$ ensures that
$\PP(Z_{k,x} \leq u) \to F_k(u)$ for every $u \in \R$. This establishes \eqref{eq:Main}.
\end{proof}

We next give a probabilistic proof of a result established in \cite[Lem.~3(b)]{PRBPP1}.

\begin{lemma}\label{Lemma:Ties}
Assume the Bateman--Horn conjecture for fixed pairs of admissible linear polynomials. Then the relative density of ties is zero.
\end{lemma}

\begin{proof}
For every $\eta>0$, Lemma~\ref{Lemma:ArithmeticDistribution} ensures that
\begin{equation*}
    0 \leq \limsup_{x \to \infty}\PP(Z_{k,x} = 0)
    \leq \limsup_{x \to \infty}\PP(-\eta<Z_{k,x}\leq\eta)
    = F_k(\eta) - F_k(-\eta).
\end{equation*}
The right side tends to zero as $\eta\downarrow 0$ by continuity. Since $Z_{k,x}=0$ means 
that $\ph(P_x-1)=\ph(P_x+k-1)$, the lemma follows.
\end{proof}

Lemmas~\ref{Lemma:ArithmeticDistribution} and \ref{Lemma:Ties} ensure that
\begin{equation*}
    \delta_k = \lim_{x \to \infty}\PP(Z_{k,x} < 0)
    = \lim_{x \to \infty}\PP(Z_{k,x} \leq 0) = F_k(0).
\end{equation*}
Moreover, $0 \leq F_k(-1) < F_k(0) < F_k(1) \leq 1$ by strict monotonicity (Lemma \ref{Lemma:FullSupport}), so $0 < \delta_k < 1$. This completes the proofs of Theorems~\ref{Theorem:LimitingLaw}(a) and \ref{Theorem:Main}(a).

\subsection{Extreme biases}\label{Subsection:ExtremeBiases}
We now prove Theorem~\ref{Theorem:Main}(d). As observed in \cite[Secs.~4--6]{PRBPP1}, small primes, particularly $3$, play a decisive role in primitive root biases. By making the contributions from other small primes vanish, we can make the contribution at $3$ dominate the random series. We first establish a uniform bound for the tail.

\begin{proposition}\label{Proposition:ExponentialTail}
For every positive even integer $k$, $y \geq 4$, and $\eta > 0$,
\begin{equation}\label{eq:ExponentialTail}
    \PP(|T_{k,y}| \geq \eta)
    \leq \exp(-\eta(y-1)\log y + O(y)),
\end{equation}
in which the implied constant is absolute.
\end{proposition}

\begin{proof}
For $z \geq y$ and $\lambda > 0$, the triangle inequality and independence provide
\begin{align*}
    \EE\exp\bigg(\lambda\bigg|\sum_{y < q \leq z}X_{q,k}\bigg|\bigg)
    &\leq \prod_{y < q \leq z}\EE e^{\lambda|X_{q,k}|}\\
    &= \prod_{y < q \leq z}
        \big(w_{q,k}(-a_q)e^{\lambda a_q}
        + w_{q,k}(0)
        + w_{q,k}(a_q)e^{\lambda a_q}\big)\\
    &= \prod_{y < q \leq z}
        \big(1 + (w_{q,k}(-a_q)+w_{q,k}(a_q))
        (e^{\lambda a_q}-1)\big)\\
    &\leq \prod_{y < q \leq z}
        \bigg(1+\frac{2(e^{\lambda a_q}-1)}{q-2}\bigg)\\
    &\leq \exp\bigg(2\sum_{y < q \leq z}
        \frac{e^{\lambda a_q}-1}{q-2}\bigg)
\end{align*}
by \eqref{eq:Local}, \eqref{eq:WeightSum}, and $1+t \leq e^t$. 
By \eqref{eq:AqLogq}, we have $0 < (y-1)a_q < 1$ for $q > y$. Let $\lambda = (y-1)\log y$.
Then the convexity inequality $y^t \leq 1+t(y-1)$ for $0 \leq t \leq 1$, applied with $t=(y-1)a_q$, yields
\begin{equation*}
    e^{\lambda a_q} - 1
    = y^{(y-1)a_q} - 1
    \leq (y - 1)^2 a_q
    < \frac{(y - 1)^2}{q - 1},
\end{equation*}
in which the final inequality follows from \eqref{eq:AqLogq}.  Therefore,
\begin{align*}
    \EE\exp\bigg(\lambda\bigg|\sum_{y < q \leq z}X_{q,k}\bigg|\bigg)
    &\leq \exp\bigg(2\sum_{y < q \leq z}
        \frac{e^{\lambda a_q}-1}{q-2}\bigg)\\
    &\leq \exp\bigg(2(y-1)^2\sum_{y < q \leq z}
        \frac{1}{(q-1)(q-2)}\bigg)\\
    &\leq \exp\bigg(2(y-1)^2\sum_{n > y}
        \frac{1}{(n-1)(n-2)}\bigg)\\
    &= \exp\bigg(2(y-1)^2\sum_{n=\lfloor y\rfloor+1}^{\infty}
        \bigg(\frac{1}{n-2}-\frac{1}{n-1}\bigg)\bigg)\\
    &= \exp\bigg(\frac{2(y-1)^2}{\lfloor y\rfloor-1}\bigg).
\end{align*}
The finite sums converge almost surely to $T_{k,y}$ as $z \to \infty$, so Fatou's lemma yields the same upper bound for $\EE e^{\lambda|T_{k,y}|}$. Markov's inequality ensures that
\begin{align*}
    \PP(|T_{k,y}| \geq \eta)
     &= \PP(e^{\lambda|T_{k,y}|}\geq e^{\lambda\eta}) 
    \leq e^{-\lambda\eta}\EE e^{\lambda|T_{k,y}|}\\
    &\leq \exp\bigg(-\eta(y-1)\log y + \frac{2(y-1)^2}{\lfloor y\rfloor-1}\bigg)\\
    &= \exp(-\eta(y-1)\log y+O(y)).
\end{align*}
Since $2(y - 1)^2/(\lfloor y\rfloor - 1) \leq 2y + 1$ for $y \geq 4$, the implied constant is absolute. The bound is uniform in $k,y,\eta$ in the stated ranges.
\end{proof}

\begin{proof}[Proof of Theorem~\ref{Theorem:Main}(d)]
Assume Bateman--Horn for fixed pairs of admissible linear polynomials. Let $3 \nmid k$, let $Q$ be the least prime not dividing $3k$, and let $y = Q-1 \geq 4$. Then $q \mid k$ for every prime $5 \leq q \leq y$, so $X_{q,k}=0$ almost surely by \eqref{eq:Local}. The third and second rows of \eqref{eq:Local}, respectively, also show that almost surely
\begin{equation*}
    S_{k,y} = X_{3,k} =
    \begin{cases}
        a_3 &\text{if $k \equiv 2 \pmod{6}$},\\
        -a_3 &\text{if $k \equiv 4 \pmod{6}$}.
    \end{cases}
\end{equation*}
Since $\delta_k = \PP(S_k \leq 0)$ and $S_k = S_{k,y}+T_{k,y}$ almost surely, it follows that
\begin{align*}
    \delta_k &= \PP(T_{k,y} \leq -a_3) &&\text{if $k \equiv 2 \pmod{6}$},\\
    1-\delta_k &= \PP(T_{k,y} > a_3) &&\text{if $k \equiv 4 \pmod{6}$}.
\end{align*}
Both right sides are bounded above by $\PP(|T_{k,y}| \geq a_3)$, which is at most
\begin{equation*}
    \exp(-a_3(Q-2)\log(Q-1)+O(Q))
    = \exp(-a_3Q\log Q+O(Q))
\end{equation*}
by Proposition~\ref{Proposition:ExponentialTail}. This proves \eqref{eq:ExponentialBias} since $a_3 = \log(3/2)$.

For each prime $Q \geq 5$, let $K$ be the product of all primes less than $Q$ other than $3$. Then $K$ and $2K$ represent the residue classes $2$ and $4$ modulo $6$, in some order, and $Q$ is the least prime not dividing $3K$ or $6K$. Letting $Q \to \infty$ through the primes, we deduce \eqref{eq:InfSup} from \eqref{eq:ExponentialBias}. Neither the infimum nor the supremum is attained by Theorem~\ref{Theorem:Main}(a). This completes the proof of Theorem~\ref{Theorem:Main}(d).
\end{proof}

\begin{remark}
For the gaps $k \in \{K,2K\}$ constructed in the preceding
proof, the prime number theorem ensures that
\begin{equation*}
    \log k = \sum_{\substack{q < Q\\q \neq 3}}\log q + O(1)
    \sim Q
\end{equation*}
as $Q \to \infty$. Consequently, $Q \sim \log k$ and
$\log Q \sim \log\log k$, so
\begin{align*}
    -Q\log Q\log(3/2) + O(Q)
    &= -(\log(3/2)+o(1))\log k\log\log k.
\end{align*}
Thus, \eqref{eq:ExponentialBias} yields
\begin{equation*}
    \begin{cases}
        \delta_k \leq k^{-(\log(3/2)+o(1))\log\log k}
        &\text{if $k \equiv 2 \pmod{6}$},\\[4pt]
        1-\delta_k \leq k^{-(\log(3/2)+o(1))\log\log k}
        &\text{if $k \equiv 4 \pmod{6}$}.
    \end{cases}
\end{equation*}
In particular, along these sequences of gaps, the relative
densities of prime pairs that defy the bias decay faster
than any fixed negative power of $k$.
\end{remark}

\section{Evaluation of the densities}\label{Section:Evaluation}

We have several goals in this section.
We first prove Theorem~\ref{Theorem:LimitingLaw}(b) in Subsection~\ref{Subsection:FourierInversion}. 
The identity $\delta_k = F_k(0)$ then yields Theorem~\ref{Theorem:Main}(b).
In Subsection~\ref{Subsection:TwinDensity}, we establish Theorem~\ref{Theorem:Main}(c), completing the proof of Theorem~\ref{Theorem:Main}.

\subsection{Fourier--Stieltjes inversion}\label{Subsection:FourierInversion}
We begin the proof of Theorem~\ref{Theorem:LimitingLaw}(b) by computing the Fourier--Stieltjes transform of $F_k$. 
The local weights in \eqref{eq:Local} give rise to its explicit factors.

\begin{lemma}\label{Lemma:Transform}
The function $\Phi_k$ in \eqref{eq:Fourier} satisfies
\begin{equation}\label{eq:CF}
    \Phi_k(t) = \int_{\R} e^{its}\,dF_k(s)
    = \EE e^{itS_k} = \prod_{q \geq 3}\EE e^{itX_{q,k}},
\end{equation}
in which the product converges locally uniformly on $\R$.
\end{lemma}

\begin{proof}
Since $F_k$ is the distribution function of $S_k$, its Fourier--Stieltjes transform is the characteristic function $\EE e^{itS_k}$. Independence ensures that
\begin{equation*}
    \EE e^{itS_{k,y}} = \prod_{3 \leq q \leq y}\EE e^{itX_{q,k}}.
\end{equation*}
The bound $|e^{its}-1| \leq |t||s|$ and \eqref{eq:L1tail} give
\begin{align*}
    \left|\EE e^{itS_k}-\EE e^{itS_{k,y}}\right|
    &\leq \EE|e^{itS_k}-e^{itS_{k,y}}| 
    = \EE|e^{itT_{k,y}}-1|\\
    &\leq |t|\EE|T_{k,y}| \leq \frac{2|t|}{\lfloor y\rfloor-1}.
\end{align*}
Thus, the partial products converge locally uniformly on $\R$ to the characteristic function of $S_k$.
By \eqref{eq:RandomLocal}, each local factor is
\begin{equation*}
    \EE e^{itX_{q,k}} = e^{-ita_q}w_{q,k}(-a_q)+w_{q,k}(0)+e^{ita_q}w_{q,k}(a_q).
\end{equation*}
The four rows of \eqref{eq:Local} give, respectively,
\begin{equation*}
    \EE e^{itX_{q,k}} =
    \begin{cases}
        1 &\text{if $q \mid k$},\\[3pt]
        1+\dfrac{e^{-ita_q}-1}{q-2} &\text{if $q \mid (k-1)$},\\[8pt]
        1+\dfrac{e^{ita_q}-1}{q-2} &\text{if $q \mid (k+1)$},\\[8pt]
        1-\dfrac{2(1-\cos(ta_q))}{q-2} &\text{if $q \nmid k(k^2-1)$}.
    \end{cases}
\end{equation*}
Substituting $a_q = \log(q/(q-1))$ and multiplying over $q \geq 3$ yields \eqref{eq:Fourier} and 
proves the desired formulas in \eqref{eq:CF}.
\end{proof}

The previous lemma establishes the infinite-product assertion
of Theorem~\ref{Theorem:LimitingLaw}(b). The next proposition
establishes its inversion formula and deduces
Theorem~\ref{Theorem:Main}(b).

\begin{proposition}\label{Prop:Inversion}
The inversion formula \eqref{eq:cdfinversion} holds for every $u \in \R$.
In particular, under the Bateman--Horn conjecture for fixed pairs of
linear polynomials, the density $\delta_k$ is given by \eqref{eq:inversion}.
\end{proposition}

\begin{proof}
Lemma~\ref{Lemma:Transform} ensures that $\Phi_k$ is the Fourier--Stieltjes transform of $F_k$. 
Since $F_k$ is continuous,
the inversion theorem of Gil--Pelaez \cite{GilPelaez} applies at
every $u$ and gives \eqref{eq:cdfinversion}.
Let $u = 0$ and use the identity $\delta_k = F_k(0)$
from Subsection~\ref{Subsection:ArithmeticIdentification}.
\end{proof}

Taken together, Lemma~\ref{Lemma:Transform} and
Proposition~\ref{Prop:Inversion} complete the proofs of
Theorems~\ref{Theorem:LimitingLaw}(b) and \ref{Theorem:Main}(b), and hence of Theorem~\ref{Theorem:LimitingLaw} in its entirety.

We clarify the convergence in \eqref{eq:cdfinversion}. For $t \neq 0$, Lemma~\ref{Lemma:Transform} gives
\begin{equation*}
    \frac{\Im(e^{-itu}\Phi_k(t))}{t}
    = \int_{\R}\frac{\sin(t(s-u))}{t}\,d\mu_k(s).
\end{equation*}
Since $|\sin(t(s-u))|/|t| \leq |s-u|$ and
\begin{equation*}
    \int_{\R}|s-u|\,d\mu_k(s)
    = \EE|S_k-u|\leq \EE|S_k|+|u|\leq 2+|u|
\end{equation*}
by Lemma~\ref{Lemma:TailMoment}, the dominated convergence theorem ensures that
\begin{equation*}
    \lim_{t \to 0}\frac{\Im(e^{-itu}\Phi_k(t))}{t}
    = \int_{\R}(s-u)\,d\mu_k(s).
\end{equation*}
Thus, the integrand in \eqref{eq:cdfinversion} extends continuously across $t = 0$. The limit as $T \to \infty$ is an ordinary
improper integral at infinity, whose convergence follows from Gil--Pelaez inversion; we do not assert absolute convergence.

\subsection{The twin-prime density conjecture}\label{Subsection:TwinDensity}

We now prove Theorem~\ref{Theorem:Main}(c). For twin primes, the finite random sums can be indexed by
pairs of coprime squarefree integers, whose prime divisors record which local contributions are negative and which are positive. The resulting description yields the formula conjectured in \cite[Conj.~2]{GarciaKahoroLuca}.

\begin{proposition}\label{Prop:TwinDensity}
Assume the Bateman--Horn conjecture for fixed pairs of linear polynomials. Then the twin-prime density $\delta_2$ is given by \eqref{eq:Twin}.
\end{proposition}

\begin{proof}
Fix $y \geq 5$ and $k=2$. By the third row of \eqref{eq:Local}, $X_{3,2} = a_3$ almost surely since $3 \mid (2+1)$ and
$1/(3-2) = 1$. Every prime $q \geq 5$ falls in the last row of \eqref{eq:Local}, since $2(2^2-1) = 6$.
Thus, the contribution at $q = 3$ equals $a_3 = \log(3/2)$, while the three contributions at $q \geq 5$ have weights
\begin{equation*}
    w_{q,2}(-a_q) = w_{q,2}(a_q) = \frac{1}{q-2}
    \qquad\text{and}\qquad
    w_{q,2}(0) = \frac{q-4}{q-2}.
\end{equation*}
Each choice of contributions at the primes $5 \leq q \leq y$ corresponds to a unique pair of positive integers $u,v$ with
$uv$ squarefree and all prime divisors of $uv$ between $5$ and $y$: $u$ is the product of the primes with contribution $-a_q$ and $v$ is the product of the primes with contribution $a_q$.
Conversely, each such pair determines all the contributions, with contribution zero at primes not dividing $uv$.
By \eqref{eq:ConfigurationProbability}, the probability of this choice is
\begin{align*}
    \prod_{q \mid uv}\frac{1}{q-2}
    \prod_{\substack{5 \leq q \leq y\\q \nmid uv}}\frac{q-4}{q-2}
    &= \left(\prod_{5 \leq q \leq y}\frac{q-4}{q-2}\right)
        \prod_{q \mid uv}\frac{1}{q-4}.
\end{align*}
Then \eqref{eq:TotientSumLog} ensures that the corresponding sum of contributions is
\begin{equation*}
    a_3 - \sum_{q \mid u}a_q + \sum_{q \mid v}a_q
    = \log\frac{3}{2} + \log\frac{\ph(u)}{u}
        - \log\frac{\ph(v)}{v}\\
    = \log\frac{3v\ph(u)}{2u\ph(v)}.
\end{equation*}
The sum is negative if and only if $\ph(u)/(2u) < \ph(v)/(3v)$. Consequently, \eqref{eq:ConfigurationProbability} gives
\begin{equation*}
    \PP(S_{2,y} < 0) =
    \left(\prod_{5 \leq q \leq y}\frac{q-4}{q-2}\right)
    \sum_{\substack{u,v \geq 1,\,uv~\mathrm{squarefree}\\
        q \mid uv\,\Rightarrow\,5 \leq q \leq y\\
        \ph(u)/(2u) < \ph(v)/(3v)}}
    \prod_{q \mid uv}\frac{1}{q-4}.
\end{equation*}
The $\Q$-linear independence of the $a_q$ established in Lemma~\ref{Lemma:Concentration} ensures that no sum with coefficient
$1$ at $a_3$ equals zero. Thus, $\PP(S_{2,y}=0) = 0$ and
\begin{equation*}
    \PP(S_{2,y} < 0) = F_{2,y}(0) \to F_2(0)
\end{equation*}
as $y \to \infty$ by Lemma~\ref{Lemma:Concentration}.
Since $F_2(0) = \delta_2$ by Theorem~\ref{Theorem:LimitingLaw}(a), we obtain \eqref{eq:Twin}. The same rational independence argument shows that the strict inequality in the summation condition in \eqref{eq:Twin} can equivalently be replaced by the nonstrict inequality, as in the original formulation of the conjecture \cite[Conj.~2]{GarciaKahoroLuca}.
\end{proof}

This completes the proof of Theorem~\ref{Theorem:Main}(c), and hence of Theorem~\ref{Theorem:Main}.


\section{Rational approximation and singularity}\label{Section:Singularity}
In this section, we prove Theorem~\ref{Theorem:Singularity}.
Although $\mu_k$ has no atoms and has full support on $\R$ by Lemmas~\ref{Lemma:Concentration} and \ref{Lemma:FullSupport}, we show that it is nevertheless singular. 
Using independent copies of the random series, we prove simultaneously that, for every positive integer $h$, the convolution power $\mu_k^{*h}$ assigns full measure to the set of logarithms of positive Liouville numbers. 
We then use the singularity of these convolution powers to establish the assertions concerning the Fourier--Stieltjes transform of $\mu_k$. All the results in this section concern the probabilistic model and do not require the Bateman--Horn conjecture.

\phantomsection\label{Not:Liouville}
Recall that an irrational real number $\xi$ is a \emph{Liouville number} if for every positive integer $m$ there exist integers $a,b$ with $b \geq 2$ such that $0 < |\xi-a/b| < b^{-m}$. Such numbers are transcendental.
A finite measure is \emph{singular continuous} if it has no atoms
and is concentrated on a Borel set of Lebesgue measure zero.
A set $S \subseteq \R$ has \emph{Hausdorff dimension} zero if for every
$s,\epsilon > 0$ it can be covered by countably many intervals
$I_j$ of length at most $\epsilon$ with
$\sum_j |I_j|^s < \epsilon$. A measure has Hausdorff dimension zero
if it is concentrated on a Borel set of Hausdorff dimension zero.

\subsection{A zero-one property}\label{Subsection:ZeroOne}
Fix a positive integer $h$. On the $h$-fold product of the probability space for $S_k$, let $X_{q,k}^{(j)}$ (with $1 \leq j \leq h$) be independent copies of the $X_{q,k}$, independent also across distinct primes. Write
\begin{equation}\label{eq:PowerSeries}
    S_k^{(j)} = \sum_{q \geq 3}X_{q,k}^{(j)}
    \qquad\text{and}\qquad U_h = \sum_{j=1}^h S_k^{(j)}.
\end{equation}
The series converge absolutely almost surely by \eqref{eq:HeadMoment}. As before, each series is defined to be zero wherever it fails to converge absolutely. The law of $U_h$ is $\mu_k^{*h}$, the $h$-fold convolution of $\mu_k$ with itself, since convolution of probability measures is the law of the sum of independent random variables with those measures as their laws. It has no atoms: for $h \geq 2$, independence and Fubini's theorem give
\begin{equation*}
    \PP(U_h = u) = \int_{\R}\PP(S_k^{(1)} = u-s)\,d\mu_k^{*(h-1)}(s) = 0
\end{equation*}
by Lemma~\ref{Lemma:Concentration}; the case $h=1$ is the lemma itself.

The following is an application of Kolmogorov's zero-one law \cite{BillingsleyMeasure}. The classical pure-type theorem of Jessen and Wintner \cite[Thm.~35]{JessenWintner} is another manifestation of the zero-one principle for infinite convolutions of discrete measures.

\begin{lemma}\label{Lemma:ZeroOne}
If a Borel set $E \subseteq \R$ satisfies $E+\log r=E$ for every positive rational number $r$, then $\mu_k^{*h}(E) \in \{0,1\}$ for every positive integer $h$.
\end{lemma}

\begin{proof}
For each prime $q\geq3$, consider the random vector $(X_{q,k}^{(1)},X_{q,k}^{(2)},\ldots,X_{q,k}^{(h)})$. 
These vectors are independent as $q$ varies. Let $C$ be the event that all $h$ series defining $S_k^{(j)}$ in \eqref{eq:PowerSeries} converge absolutely. By \eqref{eq:HeadMoment}, we have $\PP(C)=1$.

On $C$, for every $y\geq3$,
\begin{equation*}
    U_h=\sum_{3\leq q\leq y}\sum_{j=1}^h X_{q,k}^{(j)}
       +\sum_{q>y}\sum_{j=1}^h X_{q,k}^{(j)}.
\end{equation*}
Since each $X_{q,k}^{(j)}$ equals $0$, $a_q$, or $-a_q$ and $a_q=\log(q/(q-1))$, the exponential of the first sum is a positive rational number.
Since deleting finitely many terms does not affect absolute convergence, for every $y\geq 3$ we have
\begin{equation*}
    C=\bigg\{\sum_{q>y}|X_{q,k}^{(j)}|<\infty \,\,\,
        \text{for $1\leq j\leq h$}\bigg\}.
\end{equation*}
In particular, $C$ belongs to the tail $\sigma$-algebra. On $C$, the translation invariance of $E$ ensures that
\begin{equation*}
    U_h\in E\quad\iff\quad
    \sum_{q>y}\sum_{j=1}^h X_{q,k}^{(j)}\in E.
\end{equation*}
Consequently,
\begin{equation*}
    C\cap\{U_h\in E\}
    = C\cap\bigg\{\sum_{q>y}\sum_{j=1}^h
        X_{q,k}^{(j)}\in E\bigg\},
\end{equation*}
in which the tail sum is defined to be zero wherever it does not converge absolutely. Since the right side is
determined entirely by the prime coordinates $q>y$ for every $y\geq 3$, the event $C\cap\{U_h\in E\}$ belongs
to the tail $\sigma$-algebra of the independent vectors. Since $\PP(C)=1$, Kolmogorov's zero-one law yields
\begin{equation*}
    \mu_k^{*h}(E)
    = \PP(U_h\in E)
    = \PP(C\cap\{U_h\in E\})
    \in\{0,1\}. \qedhere
\end{equation*}
\end{proof}

\subsection{The Liouville property}\label{Subsection:Liouville}

In this subsection we prove Theorem~\ref{Theorem:Singularity}(a) for all positive integer convolution powers. Let $\L$ denote the set of positive Liouville numbers. Throughout this subsection, fix a positive integer $h$.
For $y\geq5$, the exponential of the finite sum
\begin{equation*}
    \sum_{j=1}^h\sum_{3\leq q\leq y}X_{q,k}^{(j)}
\end{equation*}
is a positive rational number, since the exponential of
each summand is $1$, $q/(q-1)$, or $(q-1)/q$ by
\eqref{eq:aq}. Define the random positive integer
\phantomsection\label{Not:Height}
\begin{equation*}
    M_y=\prod_{j=1}^h
        \prod_{\substack{3\leq q\leq y\\
            X_{q,k}^{(j)}\ne0}}q.
\end{equation*}
Each nonzero contribution introduces a rational factor
whose numerator and denominator are at most $q$. Consequently, if
\begin{equation*}
    \exp\bigg(\sum_{j=1}^h
        \sum_{3\leq q\leq y}X_{q,k}^{(j)}\bigg)
    =\frac{a}{b}
\end{equation*}
in which $a$ and $b$ are positive coprime integers, then $a,b\leq M_y$.

\begin{lemma}\label{Lemma:LiouvilleHeight}
For all sufficiently large $y$,
\begin{equation}\label{eq:HeightProb}
    \PP(M_y\leq y^{6h})\geq\frac{1}{2}.
\end{equation}
\end{lemma}

\begin{proof}
For each $q$ and $j$, \eqref{eq:Local} ensures that
\begin{equation*}
    \PP(X_{q,k}^{(j)}\ne0)
    =w_{q,k}(-a_q)+w_{q,k}(a_q)
    \leq\frac{2}{q-2}.
\end{equation*}
Since
\begin{equation*}
    \log M_y=\sum_{j=1}^h\sum_{3\leq q\leq y}
        \1_{\{X_{q,k}^{(j)}\ne0\}}\log q,
\end{equation*}
the linearity of expectation gives
\begin{equation*}
    \EE\log M_y
    =\sum_{j=1}^h\sum_{3\leq q\leq y}\PP(X_{q,k}^{(j)}\neq 0)\log q
    \leq 2h\sum_{3\leq q\leq y}\frac{\log q}{q-2}.
\end{equation*}
To estimate the last sum, observe that
\begin{equation*}
    \sum_{3\leq q\leq y}\frac{\log q}{q-2}
    =\sum_{3\leq q\leq y}\frac{\log q}{q}
      +2\sum_{3\leq q\leq y}\frac{\log q}{q(q-2)}
    =\log y+O(1).
\end{equation*}
Here the first sum is $\log y+O(1)$ by Mertens'
estimate \cite[Ch.~2]{MontgomeryVaughan}, and the
second sum is bounded independently of $y$ because
$\sum_{n\geq3}(\log n)/(n(n-2))$ converges. Hence
\begin{equation*}
    \EE\log M_y\leq 2h\log y+O(h),
\end{equation*}
with an absolute implied constant. Since $M_y\geq1$, Markov's inequality yields
\begin{equation*}
    \PP(M_y>y^{6h})
    =\PP(\log M_y>6h\log y)
    \leq\frac{\EE\log M_y}{6h\log y}
    \leq\frac{2h\log y+O(h)}{6h\log y}.
\end{equation*}
The upper bound is $1/3 + O(1/\log y)$, so taking complements yields \eqref{eq:HeightProb} for sufficiently large $y$.
\end{proof}

The previous lemma controls the numerator and denominator of the rational number obtained from the contributions at
primes $q\leq y$. To make this rational number a good approximation to $e^{U_h}$, we seek outcomes for which all
contributions at primes between $y$ and $y^A$ vanish and the remaining tail beyond $y^A$ is small. By choosing
$A$ sufficiently large, we can make the approximation error small relative to the bound on the denominator furnished by Lemma~\ref{Lemma:LiouvilleHeight}.

\begin{lemma}\label{Lemma:LiouvilleGap}
Fix $A>1$. Let $H_y$ be the event that the following conditions hold.
\begin{enumerate}
    \item $M_y\leq y^{6h}$.
    \item $X_{q,k}^{(j)}=0$ for all
        $y<q\leq y^A$ and $1\leq j\leq h$.
    \item $\displaystyle
        \bigg|\sum_{j=1}^h\sum_{q>y^A}
            X_{q,k}^{(j)}\bigg|\leq y^{-A/2}$.
\end{enumerate}
Then for all sufficiently large $y$,
\begin{equation}\label{eq:GoodApprox}
    \PP(H_y)\gg_{h,A}1.
\end{equation}
\end{lemma}

\begin{proof}
By Lemma~\ref{Lemma:LiouvilleHeight}, condition (a) holds with probability at least $1/2$ for sufficiently
large $y$. We now estimate the probabilities of the other two conditions.

Choose $y>5$ so large that every prime divisor of $k(k^2-1)$ is less than $y$. Then $q\nmid k(k^2-1)$
for every prime $q>y$. Independence and the last row of \eqref{eq:Local} give
\begin{align}
    &\PP(X_{q,k}^{(j)}=0
        \text{ for all }y<q\leq y^A,\ 1\leq j\leq h)
        \nonumber\\
    &\qquad=\prod_{y<q\leq y^A}
        \bigg(1-\frac{2}{q-2}\bigg)^h
        \nonumber\\
    &\qquad=\exp\bigg(h\sum_{y<q\leq y^A}
        \log\bigg(1-\frac{2}{q-2}\bigg)\bigg)
        \nonumber\\
    &\qquad=\exp\bigg(-2h\sum_{y<q\leq y^A}\frac1q
        +O\bigg(h\sum_{q>y}\frac1{q^2}\bigg)\bigg)
        \nonumber\\
    &\qquad=\exp\big(-2h(\log\log(y^A)-\log\log y)
        +O(h)\big)
        \nonumber\\
    &\qquad=\exp(-2h\log A+O(h))
        \gg_{h,A}1,
        \label{eq:GapWeight}
\end{align}
in which we used $\log(1-2/(q-2))=-2/q+O(q^{-2})$ and Mertens' estimate $\sum_{q\leq y}1/q=\log\log y+O(1)$ \cite[Ch.~2]{MontgomeryVaughan}.

For condition (c), the triangle inequality and \eqref{eq:L1tail} yield
\begin{equation*}
    \EE\bigg|\sum_{j=1}^h\sum_{q>y^A}
        X_{q,k}^{(j)}\bigg|
    \leq\sum_{j=1}^h\EE\bigg|
        \sum_{q>y^A}X_{q,k}^{(j)}\bigg|
    \leq\frac{2h}{\lfloor y^A\rfloor-1}.
\end{equation*}
Then Markov's inequality gives
\begin{equation}\label{eq:PowerTailMoment}
    \PP\bigg(\bigg|\sum_{j=1}^h\sum_{q>y^A}
        X_{q,k}^{(j)}\bigg|>y^{-A/2}\bigg)
    \leq\frac{2hy^{A/2}}{\lfloor y^A\rfloor-1}
        \ll_h y^{-A/2}.        
\end{equation}
Thus, condition (c) holds with probability at least $1/2$ for sufficiently large $y$.

The three conditions defining $H_y$ depend, respectively, on the disjoint sets of prime coordinates
\begin{equation*}
    3\leq q\leq y,\qquad
    y<q\leq y^A,\quad\text{and} \quad
    q>y^A.
\end{equation*}
As before, each infinite tail is defined to be zero on its own exceptional null set where absolute convergence fails. 
Thus, the three corresponding events are independent. Their probabilities are bounded below by positive constants
for sufficiently large $y$ by \eqref{eq:HeightProb}, \eqref{eq:GapWeight}, and \eqref{eq:PowerTailMoment}.
Multiplying these probabilities yields \eqref{eq:GoodApprox}.
\end{proof}

We next introduce the sets that describe the desired rational approximations. For each positive integer $m$, let
\phantomsection\label{Not:Em}
\begin{equation*}
    E_m=\bigg\{u\in\R:e^u\notin\Q,\quad
        \liminf_{b\to\infty}b^m
        \min_{a\in\Z}\bigg|e^u-\frac ab\bigg|=0\bigg\},
\end{equation*}
in which $b$ ranges over positive integers. The next lemma establishes the properties of these sets needed for the application of Lemma~\ref{Lemma:ZeroOne}.

\begin{lemma}\label{Lemma:LiouvilleSets}
For every positive integer $m$, the set $E_m$ is Borel
and satisfies
\begin{equation*}
    E_m+\log r=E_m
\end{equation*}
for every positive rational number $r$. Moreover,
\begin{equation}\label{eq:LiouvilleIntersection}
    \bigcap_{m\geq1}E_m=\log\L.
\end{equation}
\end{lemma}

\begin{proof}
For each positive integer $b$, the function
\begin{equation*}
    u\mapsto b^m\min_{a\in\Z}
        \bigg|e^u-\frac ab\bigg|
\end{equation*}
is continuous, since the minimum is the distance from $e^u$ to the closed set $b^{-1}\Z$. Hence the
pointwise limit inferior of these functions is Borel measurable. Since the set of logarithms of positive rational numbers is countable, $E_m$ is Borel.

Now write $r=c/d$, in which $c$ and $d$ are positive integers. A rational approximation $a/b$ to $e^u$ gives the rational approximation $ca/(db)$ to $re^u$, and
\begin{equation*}
    (db)^m\bigg|re^u-\frac{ca}{db}\bigg|
    =cd^{m-1}b^m\bigg|e^u-\frac ab\bigg|.
\end{equation*}
If $u\in E_m$, then there are arbitrarily large denominators $b$ such that the right side is
arbitrarily small. The corresponding denominators $db$ also tend to infinity. Since multiplication
by a nonzero rational number preserves irrationality, it follows that $u+\log r\in E_m$. Thus,
$E_m+\log r\subseteq E_m$. Apply the same argument to $1/r$ and obtain the reverse inclusion.

We now prove \eqref{eq:LiouvilleIntersection}.
If $u$ belongs to every $E_m$, then $e^u$ is irrational and, for every positive integer $m$, there exist
integers $a$ and $b$, with $b$ arbitrarily large, such that
\begin{equation*}
    0<\bigg|e^u-\frac ab\bigg|<b^{-m}.
\end{equation*}
Thus, $e^u$ is a positive Liouville number.

Now suppose that $\xi=e^u\in\L$. For each positive integer $j$, choose integers $a_j$ and $b_j$ with $b_j\geq2$ such that
\begin{equation*}
    0<\bigg|\xi-\frac{a_j}{b_j}\bigg|<b_j^{-j}.
\end{equation*}
The rational numbers $a_j / b_j$ converge to $\xi$. Moreover, $b_j \to \infty$ because $\xi$ is irrational (only finitely many rational numbers of bounded denominator lie in a bounded interval).
For each fixed positive integer $m$ and $j>m$, we have
\begin{equation*}
    b_j^m\bigg|\xi-\frac{a_j}{b_j}\bigg|
    <b_j^{m-j}\leq2^{m-j}\longrightarrow0.
\end{equation*}
Consequently, $u\in E_m$ for every positive integer $m$. This proves \eqref{eq:LiouvilleIntersection}.
\end{proof}

We can now combine our probability estimates with the rational approximation condition
defining $E_m$. The important point is that, for each fixed $A > 1$, the probability of $H_y$ remains bounded away from zero as $y \to \infty$.

\begin{lemma}\label{Lemma:LiouvillePositiveProbability}
For every positive integer $m$, we have $\PP(U_h\in E_m)>0$.
\end{lemma}

\begin{proof}
Fix a positive integer $m$ and let $A>12hm$. Let $H_y$ be the event in Lemma~\ref{Lemma:LiouvilleGap} that corresponds to this choice of $A$.
By absolute convergence, almost surely
\begin{equation*}
    U_h=\sum_{j=1}^h\sum_{3\leq q\leq y}X_{q,k}^{(j)}
        +\sum_{j=1}^h\sum_{y<q\leq y^A}X_{q,k}^{(j)}
        +\sum_{j=1}^h\sum_{q>y^A}X_{q,k}^{(j)}.
\end{equation*}
On $H_y$, condition (a) of Lemma~\ref{Lemma:LiouvilleGap}
ensures that the exponential of the first sum is a positive
rational number $a/b$ in lowest terms with
$a,b\leq M_y\leq y^{6h}$.  Conditions (b) and (c) of the same lemma ensure that the second
sum vanishes and the third sum has absolute value at most $y^{-A/2}$.
Consequently, on $H_y$ we have, almost surely,
\begin{equation*}
    \bigg|U_h-\log\frac ab\bigg|\leq y^{-A/2}
    \qquad\text{and}\qquad a,b\leq y^{6h}.
\end{equation*}

To obtain infinitely many such approximations with positive probability, consider $y=2^n$ for $n=1,2,\ldots$.
By \eqref{eq:GoodApprox}, there is a constant $c>0$ such that $\PP(H_{2^n})\geq c$ for all sufficiently
large $n$. Continuity from above ensures that
\begin{equation*}
    \PP\bigg(\limsup_{n\to\infty}H_{2^n}\bigg)
    =\PP\bigg(\bigcap_{N\geq1}
        \bigcup_{n\geq N}H_{2^n}\bigg)
    =\lim_{N\to\infty}
        \PP\bigg(\bigcup_{n\geq N}H_{2^n}\bigg)
    \geq c>0.
\end{equation*}
Note that this argument requires only a uniform positive lower bound on the probabilities of the events $H_{2^n}$, not independence among them.
Intersecting $\limsup_{n\to\infty}H_{2^n}$ with the event of probability one on which all $h$ series in \eqref{eq:PowerSeries} converge absolutely does not alter its probability. Since the law of $U_h$ has no atoms, as established
following \eqref{eq:PowerSeries} using Lemma~\ref{Lemma:Concentration}, and the positive rational numbers form a countable set, we may also disregard the event $e^{U_h}\in\Q$ without changing this positive probability.

For each remaining outcome in $\limsup_{n\to\infty}H_{2^n}$, let $u=U_h$ and $\xi=e^u$.
There are arbitrarily large $y=2^n$ and corresponding positive rationals $a/b$ in lowest terms such that
\begin{equation*}
    \bigg|u-\log\frac ab\bigg|\leq y^{-A/2}
    \qquad\text{and}\qquad a,b\leq y^{6h}.
\end{equation*}
The mean value theorem applied to the exponential function yields
\begin{align*}
    b^m\bigg|\xi-\frac ab\bigg|
    &=b^m|e^u-e^{\log(a/b)}|
    \leq b^m e^{u+y^{-A/2}}
        \bigg|u-\log\frac ab\bigg|\\
    &\leq e^{u+y^{-A/2}}y^{6hm-A/2}
        \to 0
\end{align*}
since $\log(a/b) \leq u + y^{-A/2}$ and $A > 12hm$. Moreover, $a/b \to \xi$ for these approximations.
The reduced denominators tend to infinity because $a/b \to \xi$, the limit $\xi$ is irrational, and only finitely many reduced rationals of bounded denominator lie in a bounded interval. Thus,
\begin{equation*}
    \liminf_{b\to\infty}b^m
        \min_{a\in\Z}\bigg|\xi-\frac ab\bigg|=0,
\end{equation*}
and hence $u\in E_m$. Since the set of outcomes under consideration has positive probability, we conclude
that $\PP(U_h\in E_m)>0$.
\end{proof}

The previous lemma supplies rational approximations of the required quality with positive probability
for each prescribed $m$. The translation invariance of $E_m$ allows us to use the
zero-one property to obtain the desired almost-sure assertion.

\begin{proposition}\label{Proposition:Liouville}
For every positive integer $h$, the law of $U_h$
is concentrated on $\log\L$, which has Hausdorff
dimension zero.
\end{proposition}

\begin{proof}
Lemma~\ref{Lemma:LiouvillePositiveProbability} ensures that $\PP(U_h\in E_m)>0$ for every positive integer $m$.
Since $E_m$ is Borel and invariant under translations by logarithms of positive rational numbers by
Lemma~\ref{Lemma:LiouvilleSets}, it follows from Lemma~\ref{Lemma:ZeroOne} that
\begin{equation*}
    \PP(U_h\in E_m)=1.
\end{equation*}
Since this holds for every positive integer $m$,
\eqref{eq:LiouvilleIntersection} yields
\begin{equation*}
    \mu_k^{*h}(\log\L)
    =\PP(U_h\in\log\L)
    =\PP\bigg(U_h\in\bigcap_{m\geq1}E_m\bigg)=1.
\end{equation*}
Thus, the law of $U_h$ is concentrated on $\log\L$.

The Jarn\'{\i}k--Besicovitch theorem implies that $\L$ has
Hausdorff dimension zero; see \cite[Thm.~5.2]{Bugeaud} or \cite[Thm.~10.5]{Harman}.
Since the logarithm is Lipschitz on each interval $[1/n,n]$ for $n \geq 2$, each set $\log(\L \cap [1/n,n])$ has Hausdorff dimension zero. The countable stability of Hausdorff dimension and
\begin{equation*}
    \log\L=\bigcup_{n\geq2}\log(\L\cap[1/n,n]),
\end{equation*}
ensure that $\log\L$ has Hausdorff dimension zero.
\end{proof}

Since $\log\L$ has Lebesgue measure zero and every $\mu_k^{*h}$ has no atoms,
Proposition~\ref{Proposition:Liouville} ensures that these measures are singular continuous. In particular, for $h=1$, the Lebesgue differentiation theorem for measures identifies $F_k'$ almost everywhere with the density of the absolutely continuous part of
$\mu_k$. Since $\mu_k$ is singular, $F_k'=0$ Lebesgue almost everywhere. This completes the proof
of Theorem~\ref{Theorem:Singularity}(a).

\subsection{Fourier decay}\label{Subsection:FourierDecay}
We now prove Theorem~\ref{Theorem:Singularity}(b). Suppose toward a contradiction that $\Phi_k \in L^r(\R)$ for some $r > 0$. 
Let $h$ be a positive integer such that $2h \geq r$. Since $|\Phi_k| \leq 1$ by \eqref{eq:CF}, it follows that
\begin{equation*}
    \int_{\R}|\Phi_k(t)^h|^2\,dt
    \leq \int_{\R}|\Phi_k(t)|^r\,dt < \infty.
\end{equation*}
Since $\mu_k^{*h}$ is the law of the sum $U_h$ of $h$ independent copies of $S_k$, we have
\begin{equation*}
    \int_{\R}e^{its}\,d\mu_k^{*h}(s) = \EE e^{itU_h} = \Phi_k(t)^h
\end{equation*}
by independence. 
Use the Fourier transform convention
$\widehat{f}(t)=\int_{\R}e^{its}f(s)\,ds$, extended to
$L^2(\R)$ by Plancherel's theorem. Since
$\Phi_k^h\in L^2(\R)$, there is a function $f\in L^2(\R)$
with $\widehat{f}=\Phi_k^h$ almost everywhere.
For $g\in C_c^{\infty}(\R)$, Fourier inversion gives
\begin{equation*}
    g(s)=\frac{1}{2\pi}\int_{\R}
        e^{its}\widehat{g}(-t)\,dt.
\end{equation*}
Integrating against $\mu_k^{*h}$ and applying Fubini's
theorem and the bilinear form of Plancherel's identity,
we obtain
\begin{align*}
    \int_{\R}g(s)\,d\mu_k^{*h}(s)
    &=\frac{1}{2\pi}\int_{\R}\int_{\R}
        e^{its}\widehat{g}(-t)\,dt\,d\mu_k^{*h}(s)\\
    &=\frac{1}{2\pi}\int_{\R}
        \bigg(\int_{\R}e^{its}\,d\mu_k^{*h}(s)\bigg)
        \widehat{g}(-t)\,dt\\
    &=\frac{1}{2\pi}\int_{\R}
        \Phi_k(t)^h\widehat{g}(-t)\,dt\\
    &=\frac{1}{2\pi}\int_{\R}
        \widehat{f}(t)\widehat{g}(-t)\,dt\\
    &=\int_{\R}f(s)g(s)\,ds.
\end{align*}
Fubini's theorem applies since $\widehat{g}\in L^1(\R)$
and $\mu_k^{*h}$ is a probability measure. Since $f\in L^2(\R)\subseteq L^1_{\mathrm{loc}}(\R)$,
equality on $C_c^{\infty}(\R)$ implies that $\mu_k^{*h}(B) = \int_B f(s)\,ds$ for every bounded Borel set $B$.

Thus, $\mu_k^{*h}$ is absolutely continuous with respect to Lebesgue measure.  
Since this contradicts Theorem~\ref{Theorem:Singularity}(a), we conclude that $\Phi_k \notin L^r(\R)$ for every $r > 0$.

If $\Phi_k(t) = O(|t|^{-\alpha})$ as $|t| \to \infty$ for some
$\alpha > 0$, then $\Phi_k \in L^r(\R)$ for any $r > 1/\alpha$,
since $|\Phi_k| \leq 1$ on bounded intervals. This is impossible.
This completes the proof of Theorem~\ref{Theorem:Singularity}(b),
and hence of Theorem~\ref{Theorem:Singularity}. \qed

\appendix
\section{Notation guide}\label{Appendix:Notation}
The letters $p,q,\ell$ always denote primes; $k$ is a positive even integer. We collect the principal notation with references to the relevant definitions.
\begin{itemize}[leftmargin=*,itemsep=3pt]
    \item $\ph(n)$\dotfill Euler's totient function (p.~\pageref{Not:Totient})
    \item $\1_A$\dotfill indicator of the condition or event $A$ (p.~\pageref{Not:Indicator})
    \item $\#$\dotfill cardinality (p.~\pageref{Not:PrimePairs})
    \item $\P_k(x) = \{p \leq x:p\text{ and }p+k\text{ are prime}\}$\dotfill (p.~\pageref{Not:PrimePairs})
    \item $\pi_k(x) = \#\P_k(x)$ \dotfill (p.~\pageref{Not:PrimePairs})
    \item $Q$\dotfill least prime not dividing $3k$ (extreme biases) (p.~\pageref{eq:ExponentialBias})
    \item $\delta_k$\dotfill relative density of pairs with $\ph(p-1)<\ph(p+k-1)$ (p.~\pageref{eq:delta})
    \item $C_k = \prod_{q \mid k}\frac{q}{q-1}\prod_{q \nmid k}\left(1-\frac{1}{(q-1)^2}\right)$\dotfill (p.~\pageref{Not:Ck})
    \item $\A_k(M) = \{r \in \Z/M\Z:\gcd(r(r+k),M)=1\}$\dotfill (p.~\pageref{Not:Admissible})
    \item $\omega(M)$\dotfill number of distinct prime divisors of $M$ (p.~\pageref{eq:InadmissiblePairs})
    \item $a_q = \log \frac{q}{q-1}$\dotfill (p.~\pageref{eq:aq})
    \item $L_{k,y}(p) = \sum_{3 \leq q \leq y}a_q(\1_{q \mid (p+k-1)}-\1_{q \mid (p-1)})$\dotfill (p.~\pageref{eq:Truncations})
    \item $w_{q,k}(v)$\dotfill local weight of $v \in \{-a_q,0,a_q\}$ (p.~\pageref{eq:LocalWeightDefinition})
    \item $X_{q,k}$\dotfill independent local random variable (p.~\pageref{eq:RandomLocal})
    \item $\PP,\EE$\dotfill probability and expectation (p.~\pageref{eq:RandomLocal})
    \item $S_{k,y} = \sum_{3 \leq q \leq y}X_{q,k}$\dotfill finite random sum (p.~\pageref{eq:RandomHead})
    \item $F_{k,y}(u) = \PP(S_{k,y} \leq u)$\dotfill distribution function of $S_{k,y}$ (p.~\pageref{eq:RandomHead})
    \item $S_k = \sum_{q \geq 3} X_{q,k}$\dotfill limiting random series (p.~\pageref{eq:RandomSeries})
    \item $T_{k,y} = \sum_{q > y} X_{q,k}$\dotfill random tail (p.~\pageref{eq:RandomSeries})
    \item $F_k(u) = \PP(S_k \leq u)$\dotfill limiting distribution function (p.~\pageref{eq:LimitLaw})
    \item $\mu_k$\dotfill law of $S_k$ (p.~\pageref{eq:LimitLaw})
    \item $P_x$\dotfill prime chosen uniformly from $\P_k(x)$ (p.~\pageref{eq:ArithmeticRandom})
    \item $Z_{k,x}$\dotfill log totient quotient of a uniform prime pair (p.~\pageref{eq:ArithmeticRandom})
    \item $\widehat f(t)=\int_{\R}e^{its}f(s)\,ds$\dotfill Fourier transform (p.~\pageref{Subsection:FourierDecay})
    \item $\Phi_k(t) = \EE e^{itS_k}$\dotfill characteristic function of $S_k$ (pp.~\pageref{eq:Fourier}, \pageref{eq:CF})
    \item $X_{q,k}^{(j)},S_k^{(j)}$\dotfill independent copies of $X_{q,k},S_k$ (p.~\pageref{eq:PowerSeries})
    \item $U_h$\dotfill sum of $h$ independent copies of $S_k$ (p.~\pageref{eq:PowerSeries})
    \item $\mu_k^{*h}$\dotfill $h$-fold convolution power, law of $U_h$ (p.~\pageref{eq:PowerSeries})
    \item $\L$\dotfill set of positive Liouville numbers (p.~\pageref{Not:Liouville})
    \item $M_y$\dotfill product controlling the rational numerator and denominator (p.~\pageref{Not:Height})
    \item $H_y$\dotfill event of good rational approximation (p.~\pageref{eq:GoodApprox})
    \item $E_m$\dotfill set defined by the rational approximation condition (p.~\pageref{Not:Em})
\end{itemize}

\bibliographystyle{amsplain}
\bibliography{PRBPP2}

\end{document}